\documentclass[11pt]{article}
\usepackage{epsfig}
\usepackage{amssymb,amsmath,amsthm,amscd}
\usepackage{latexsym}

\newtheorem{thm}{Theorem}[section]

\newtheorem{lem}[thm]{Lemma}

\theoremstyle{definition}

\newcommand{\be}{\begin{equation}}
\newcommand{\ee}{\end{equation}}

\newcommand{\R}{\mathbb{R}}
\newcommand{\N}{\mathbb{N}}
\newcommand{\E}{\mathbb{E}}

\def \calf {{  {\mathcal{F}} }}

\def \cals {{  {\mathcal{S}}  }}
\def \calm {{  {\mathcal{M}}  }}
\def \calo {{  {\mathcal{O}}  }}

 \def  \eps { { \varepsilon } }

\begin{document}

\baselineskip=1.2\baselineskip

\pagestyle{plain}
\title{ Invariant Measures of  Stochastic FitzHugh-Nagumo Systems
 on Thin Domains\footnote{This work was supported
 by NSFC (11971394 and 12371178) and
 Sichuan Science and Technology Program (2023ZYD0002).}}

\author{{Ran Li, Dingshi Li, Yusen Lin\footnote{Corresponding authors:
linyusen@my.swjtu.edu.cn (Y. Lin).}}
 \\{ \small\textsl{School of Mathematics, Southwest Jiaotong University, Chengdu, 610031, P. R. China}}}

\date{}
\maketitle

{ \bf Abstract} \ \ \
This paper deals with   the continuity of invariant measures
of stochastic  FitzHugh-Nagumo systems  on  thin domains.
We first  show  the   existence  of invariant measures
of  the   stochastic equations
in a bounded domain in $\R^{n+1}$
which can be viewed as a perturbation
of  a bounded domain in $\R^n$. We finally prove that
any limit point of a tight sequence of invariant measures of the FitzHugh-Nagumo systems must
be an invariant measure of the corresponding limiting system as  the  $(n+1)$-dimensional
thin domains collapses  onto an $n$-dimensional domain. In particular, when the invariant measure  is
unique,  the invariant measures of the perturbed systems converge to that of the
limiting system.



\section{Introduction}
\setcounter{equation}{0}

Let $\mathcal Q$
be a smooth bounded domain in $  \mathbb{R}^n$
 and  $\mathcal O_\varepsilon$
 be the following $n+1$ dimensional region
 \[
{\mathcal{O}}_\varepsilon   = \left\{ {x=\left( {x^{\ast},x_{n+1}} \right)|x^{\ast}=(x_1,\ldots,x_n) \in \mathcal Q
\,\,\text{and}\,\,0 < x_{n+1} < \varepsilon g\left( x^{\ast} \right)} \right\},
\]
where
$0<\varepsilon\leq 1$
and $g\in C^2(\overline {\mathcal Q}, (0,+\infty))$ which implies that
  there exist
  positive constants $\underline{g}$ and $\overline{g}$ such that
\begin{equation}\label{a1}
\underline{g} \le g\left( {x^{\ast} } \right) \le\overline{g},\quad\forall x^{\ast}  \in \overline {\mathcal Q}.
\end{equation}
Denote $\mathcal{O}=\mathcal Q \times (0,1)$ and  $\widetilde{\mathcal O} = \mathcal Q \times [0,\overline{g}]$
 which contains $\mathcal O_\varepsilon$ for $0<\varepsilon\leq 1.$

In this paper, we
will  study the limiting behavior of
  invariant measures of the stochastic
FitzHugh-Nagumo System  on
$\mathcal O_{\varepsilon}$ as $\varepsilon$ tends to zero:
\begin{equation}\label{eu1}
\left\{ \begin{array}{l}
d\hat{u}^\varepsilon\left( t \right) - \Delta \hat{u}^\varepsilon\left( t \right)dt+\alpha \hat{v}^\varepsilon\left( t \right)dt
= (F\left( {x,\hat{u}^\varepsilon\left( t \right)} \right)+G_1(x))dt\\
\quad\quad + \sum\limits_{k = 1}^\infty  {\left( {{{\sigma} _{1,k}}\left( x \right) + {\varpi _{1,k}}
 \left( {\hat{u}^\varepsilon\left( t \right)} \right)}
  \right)d{W_k}\left( t \right),\quad x \in {\mathcal O_\varepsilon },\,\
  t > 0},  \\
  d\hat{v}^\varepsilon\left( t \right)+\gamma\hat{v}^\varepsilon\left( t \right)dt -\beta\hat{u}^\varepsilon\left( t \right)dt
= G_2(x)dt \\
\quad\quad+ \sum\limits_{k = 1}^\infty  {\left( {{{\sigma} _{2,k}}\left( x \right) + {\varpi _{2,k}}
 \left( {\hat{v}^\varepsilon\left( t \right)} \right)}
  \right)d{W_k}\left( t \right),\quad x \in {\mathcal O_\varepsilon },\,\
  t > 0},  \\
\frac{{\partial \hat{u}^\varepsilon}}{{\partial {\nu_\varepsilon }}} = 0,
\quad\frac{{\partial \hat{v}^\varepsilon}}{{\partial {\nu_\varepsilon }}} = 0,
\quad x \in \partial {\mathcal O_\varepsilon },
\end{array} \right.
\end{equation}
with initial data
\begin{equation}\label{eu2}
\hat{u}^\varepsilon \left( 0,x \right) ={\hat \xi_1}^\varepsilon(x),
\quad \hat{v}^\varepsilon \left( 0,x \right) ={\hat \xi_2}^\varepsilon(x),\quad x\in \mathcal O_\varepsilon,
\end{equation}
where  $\nu_\varepsilon$ is the
unit outward  normal vector  to  $\partial \mathcal O_\varepsilon$, $\gamma$, $\alpha$ and $\beta$ are positive constants,
$F$ is nonlinear function defined on
${\widetilde {\mathcal O}}\times \mathbb{R}$,
$G_i$ and ${\sigma} _{i,k}$  are functions defined on ${\widetilde {\mathcal O}}$,
$\varpi _{i,k}: \R\rightarrow \R$
is a  nonlinear function
for each  $i=1,2$ and $k\in \N$,
and $(W_k)_{k\in \mathbb N}$ is a sequence of independent
standard Wiener processes on a complete filtered probability space $
( \Omega ,\mathcal F, \{\mathcal F_t  \}_{t \ge 0} ,P )$  satisfying  the usual condition.
The domain $\mathcal O_{\varepsilon}$ is
the so-called thin domain when $\varepsilon$ is small.

As $\varepsilon\rightarrow 0$,  the thin domain $\mathcal O_\varepsilon$
collapses to an $n$-dimensional domain.
We  are interested in the limiting behavior of
a family of invariant measures
  \eqref{eu1}-\eqref{eu2}  as $\varepsilon\rightarrow 0$.
  As will show later, any limit  of a tight sequence of
     invariant measures of    \eqref{eu1}-\eqref{eu2}
       as $\varepsilon\rightarrow 0$ must be an invariant measure
       of the    limiting   system  defined on
      $\mathcal Q$ as given by:
\begin{equation}{\label{eu3}}
\left\{ \begin{array}{l}
d{u^0}\left( t \right) - \frac{1}{g}\sum\limits_{i = 1}^n {{{\left( {gu_{{y_i}}^0} \right)}_{{y_i}}}dt+\alpha v^{0}(t)dt
 = F\left( {\left( {{y^*},0} \right),{u^0}} \right)dt} +G_1(\left( {{y^*},0} \right))dt\\
\quad\quad + \sum\limits_{k = 1}^\infty  {\left( {{\sigma _{2,k}}\left( {\left( {{y^*},0} \right)} \right)
+ {\varpi_{2,k}}\left( {{u^0}\left( t \right)}
 \right)} \right)d{W_k}\left( t \right),\quad {y^*}
 = \left( {{y_1}, \ldots ,{y_n}} \right) \in \mathcal Q,\,\,t > 0,} \\
 d{v^0}\left( t \right)+\gamma v^0(t)dt-\beta u^{0}(t)dt =G_2(\left( {{y^*},0} \right))dt\\
\quad\quad + \sum\limits_{k = 1}^\infty  {\left( {{\sigma _{2,k}}\left( {\left( {{y^*},0} \right)} \right)
+ {\varpi_{2,k}}\left( {{v^0}\left( t \right)}
 \right)} \right)d{W_k}\left( t \right),\quad {y^*} \in \mathcal Q,\,\,t > 0,} \\
\frac{{\partial u^0}}{{\partial \nu_0}} = 0,\quad\frac{{\partial v^0}}{{\partial \nu_0}} = 0,\quad y^* \in
\partial {\mathcal Q},
\end{array} \right.
\end{equation}
 with  initial condition
 \begin{equation}{\label{eu4}}
 u^0(0,y^{\ast})= \xi^0_1(y^{\ast}),\quad v^0(0,y^{\ast})= \xi^0_2(y^{\ast}),\quad y^{\ast}\in \mathcal Q,
 \end{equation}
 where $\nu_0$ is the unit outward normal vector
 to $\partial \mathcal Q$.

The limiting behavior of attractors of   deterministic PDEs  on thin domains
  was firstly studied by
  Hale and Raugel \cite{hale1992reaction, hale1992damped}.
  This subject is further studied by
  many experts since then, see, e.g.,
 \cite{hale1995reaction, arrieta2006dynamics,
  A1, A2,  ciuperca1996reaction, prizzi2001effect,
 raugel1993navier}.
 In the real world, we need to consider the influence of random factors.
 The concept of random  attractors for random dynamical systems was introduced by the authors
in \cite{CDF97,CF94}, and the limiting behavior  of such attractors for
systems  was  on thin domains established in \cite{caraballo2007synchronization,
 li2018limiting,
  li2019limiting, li2017limiting, li2018regular, shi2019asymptotic} and the references therein.

Invariant measures
can be used to describe the  statistical dynamics of
random differential equations, which have been extensively
investigated in the literature,
see, e.g.,  \cite{brzezniak2017invariant,brzezniak2016invariant, eckmann2001invariant,
 kim2006invariant,wang2019dynamicsf,
wang2019dynamics,misiats2016existence,chen2021invariant}.
In particular, the
  limiting behavior of invariant measures
of stochastic equations
was   recently investigated in
\cite{li2021limiting, li2021periodic, chen2020limiting,liu22,liu2022,HJLY16}.
In the case that  the invariant measure is unique,
the limiting behavior  of invariant measures of the
stochastic   Navier-Stokes equations
defined in a three-dimensional
   thin domain $\mathbb{T}^2\times(0, \epsilon)$
   was investigated by
 Chueshov and Kuksin \cite{chueshov2008random, chueshov2008stochastic}
 where $\epsilon>0$ is a small parameter and
  $\mathbb{T}^2$ is a two-dimensional torus.

The FitzHugh-Nagumo system was proposed as a mathematical model to
describe the signal transmission across axons in neurobiology in \cite{Fit61,NAY62}.
The long-term behavior of this deterministic or stochastic system
 is extensively studied, such as attractors \cite{GW18, LY16, Wang09,Zhao21,Huang17,Wang2008},
 invariant manifolds \cite{ZS21}, and invariant measures \cite{WGW21}, etc.

 In this paper,  under some  conditions, we
    prove the existence of invariant
 measures of the stochastic equations defined on the
  fixed domain $\calo$, which is converted from \eqref{eu1}-\eqref{eu2}
  for every $\varepsilon>0$.
  Then, based on  the uniform estimates of solutions
  with respect to $\varepsilon$, we
    show any limit point of a tight sequence of invariant measures of  \eqref{eu1}-\eqref{eu2} must
be an invariant measure of \eqref{eu3}-\eqref{eu4} defined on
   $\mathcal Q$ as  the   thin domains collapses. In particular, when the invariant measure  is
unique,  the invariant measures of the perturbed systems converge to that of the
limiting system.

The outline of this paper is  as follows.
 In the next section, we reformulate
  problem \eqref{eu1}-\eqref{eu2}
  and introduce a stochastic system
  defined on the fixed domain $\mathcal O$.
    Section 3   is devoted to the  uniform
    estimates of  solutions  for both  systems  \eqref{eu1}-\eqref{eu2}
    and \eqref{eu3}-\eqref{eu4}.
    In the last two sections, we prove the
     existence  and the convergence  of invariant measures of
    the  stochastic  equations, respectively.
    The letters $c_i$, $i\in \N,$ are generic positive constants which may change their values from
line to line or even in the same line.

\section{Abstract Formulation of Stochastic Equations}
\setcounter{equation}{0}

In this section, we discuss the assumptions on the
nonlinear terms   and reformulate  \eqref{eu1}
in the fixed domain $\mathcal{O}$.
Throughout this paper, we assume
  $G_i, {\sigma} _{i,k}\in L^\infty( { {\widetilde {\mathcal O}} } )$
  for  $i=1,2$ and every $k\in \N$ such that
   \begin{align}\label{cs1}
   \sum\limits_{k = 1}^\infty  {\left\| {\sigma _{i,k} } \right\|_{L^\infty
   \left( {\widetilde \calo} \right)}^2 }<\infty,
   \end{align}
   and
   \begin{align}\label{cs2}
   \left| {\frac{{\partial \sigma_{i,k}\left( {x} \right)}}{{\partial x}}}
\right| \le \sigma^{*}_{i,k} \left( x \right),
\end{align}
where $\sigma^{*}_{i,k} \in {L^\infty( { {\widetilde {\mathcal O}} } )}$
with
$
\sum\limits_{k = 1}^\infty  {\left\| {\sigma _{i,k}^* }
\right\|_{L^\infty  \left( {\widetilde \calo} \right)}^2 }  < \infty$.
For $i=1,2$ and every $ k \in \N$,
suppose   $\varpi_{i,k}: \R\rightarrow \R$  is
a  smooth function such that  for  all  $s_1,s_2\in {\mathbb{R}}$,
\begin{align}
& \left| {\varpi _{i,k} \left( s_1 \right)} \right| \le \beta _{i,k}  + \gamma _{i,k} \left| s_1 \right|. \label{cv1} \\
%& \left| {\varpi _k^{'} \left( s_1 \right)}
% \right| \le \varpi _k^{*}   \label{cv2}\\
& \left| {\varpi _{i,k} \left( {s_1 } \right) - \varpi _{i,k} \left( {s_2 } \right)} \right|
\le L_{i,k} \left| {s_1  - s_2 } \right|, \label{cv3}
 \end{align}
where $\beta _{i,k}, \gamma _{i,k}$ and $L_{i,k}$ are positive constants satisfying
$\sum\limits_{k = 1}^\infty ( {\beta _{i,k}^2 }  + \gamma _{i,k}^2
  + L_{i,k}^2 ) < \infty.
$

 For the nonlinear drift term $F$, we assume that
  for all $x\in \widetilde{\mathcal O}$ and $s\in {\mathbb{R}}$,
\begin{align}
 &F\left( x,s \right)s \le  - \lambda_1  \left| s \right|^p +\varphi_1(x), \label{cf1}\\
  &\left| {F\left(x, s \right)} \right| \le \lambda _2
   \left| s \right|^{p - 1} +\varphi_2(x), \label{cf2}\\
& \frac{{\partial F\left( {x,s} \right)}}{{\partial s}} \le \varrho,\label{cf3}\\
&\left| {\frac{{\partial F\left( {x,s} \right)}}{{\partial x}}}
\right| \le \psi _3 \left( x \right),\label{cf4}
 \end{align}
 where $p\geq2$, $\lambda_1$, $\lambda_2$ and $\varrho$  are positive constants
 and $\varphi _1, \varphi _2,\psi _3
  \in {L^\infty( { {\widetilde {\mathcal O}} } )}.$
 In the sequel, we will  assume
 that  $\sum\limits_{k = 1}^\infty   \gamma _{i,k}^2
 $, $i=1,2$,
 is sufficiently small in the sense that
\begin{align}\label{La}
 \sum\limits_{k = 1}^\infty  {(\gamma _{1,k}^2+\gamma _{2,k}^2+\frac{1}{2}L_{2,k}^2) }
 <{\frac 14} {\overline \lambda},
\end{align}
where $\overline \lambda =\min\{\lambda_1, \gamma\}$.   Then     we fix a positive number $\lambda$
such that
 \begin{align}\label{La1}
4 \sum\limits_{k = 1}^\infty  {(\gamma _{1,k}^2+\gamma _{2,k}^2) }
<\lambda<\overline \lambda,
 \end{align}
and set
\begin{equation}
\label{Ftof}
f(x,s) = F(x,s) +\lambda s
\end{equation}
 for all
$x\in \widetilde{\mathcal O}$ and $s\in {\mathbb{R}}$.
Then it follows   from \eqref{cf1}-\eqref{cf4} that
there exist positive numbers
$\alpha_1$, $\alpha_2$, $\varrho_1$,
$c_1$  and $c_2$   such that
\begin{align}
 &f\left( x,s \right)s \le  - \alpha_1  \left| s \right|^p +\varphi_1(x) +c_1, \label{c3.1a2}\\
  &\left| {f\left(x, s \right)} \right| \le \alpha _2 \left| s \right|^{p - 1} +\varphi_2(x)
  +c_2 , \label{c3.2a2}\\
& \frac{{\partial f\left( {x,s} \right)}}{{\partial s}} \le \varrho_1 ,\label{c3.3}\\
&\left| {\frac{{\partial f\left( {x,s} \right)}}{{\partial x}}} \right| \le \psi_3 \left( x \right).\label{c3.4}
 \end{align}
For convenience, we write $\psi_1(x) = \varphi_1(x) +c_1$
and  $\psi_2(x) = \varphi_2(x) +c_2$
 for $x\in \widetilde{\mathcal O}$ and $s\in {\mathbb{R}}$. Obviously,
  $\psi_1, \psi_2\in {L^\infty( { {\widetilde {\mathcal O}} } )}.$

 With this notation,     \eqref{c3.1a2}
  and \eqref{c3.2a2} can be written as
\begin{align}
 &f\left( x,s \right)s \le  - \alpha_1  \left| s \right|^p +\psi_1(x) ,
  \label{c3.1}\\
  &\left| {f\left(x, s \right)} \right| \le \alpha _2 \left|
  s \right|^{p - 1} +\psi_2(x) . \label{c3.2}
 \end{align}

By   \eqref{eu1} and  \eqref{Ftof}  we get  for  $ t > 0$,
\begin{equation}{\label{aehu2}}
\left\{ \begin{array}{l}
d\hat{u}^\varepsilon\left( t \right) -( \Delta \hat{u}^\varepsilon\left( t \right)-\lambda u^\varepsilon(t))dt
+\alpha \hat{v}^\varepsilon\left( t \right)dt
= (f\left( {x,\hat{u}^\varepsilon\left( t \right)} \right)+G_1(x))dt\\
\quad\quad + \sum\limits_{k = 1}^\infty  {\left( {{{\sigma} _{1,k}}\left( x \right) + {\varpi _{1,k}}
 \left( {\hat{u}^\varepsilon\left( t \right)} \right)}
  \right)d{W_k}\left( t \right),\quad x \in {\mathcal O_\varepsilon }},  \\
  d\hat{v}^\varepsilon\left( t \right)+\gamma\hat{v}^\varepsilon\left( t \right)dt -\beta\hat{u}^\varepsilon\left( t \right)dt
= G_2(x)dt \\
\quad\quad+ \sum\limits_{k = 1}^\infty  {\left( {{{\sigma} _{2,k}}\left( x \right) + {\varpi _{2,k}}
 \left( {\hat{v}^\varepsilon\left( t \right)} \right)}
  \right)d{W_k}\left( t \right),\quad x \in {\mathcal O_\varepsilon }},  \\
\frac{{\partial \hat{u}^\varepsilon}}{{\partial {\nu_\varepsilon }}} = 0,
\quad\frac{{\partial \hat{v}^\varepsilon}}{{\partial {\nu_\varepsilon }}} = 0,
\quad x \in \partial {\mathcal O_\varepsilon },
\end{array} \right.
\end{equation}
 with  initial condition
 \begin{equation}{\label{aehu3}}
\hat u^\varepsilon(0,x)={\hat\xi}^\varepsilon(x),\quad x\in \mathcal O_\varepsilon.
 \end{equation}

We  now  transfer  problem  \eqref{aehu2}-\eqref{aehu3}  into
a boundary value problem  in  the fixed domain $\mathcal O$.
As usual,   define
$T_\varepsilon: \mathcal O_\varepsilon \rightarrow \mathcal O$
by
$T_\varepsilon (x^{\ast}, x_{n+1})
= \left (x^{\ast}, {\frac {x_{n+1}}{\varepsilon g(x^{\ast})}} \right )
$ for $x= (x^{\ast}, x_{n+1}) \in
 \mathcal O_\varepsilon$. Let $y=(y^{\ast}, y_{n+1}) =
T_\varepsilon (x^{\ast}, x_{n+1})$. Then we  have
\[
x^{\ast} = y^{\ast}  ,\quad\quad x_{n+1}  = \varepsilon g\left( {y^{\ast} } \right)y_{n+1}.
\]
The Jacobian matrix
of  $T_\varepsilon$  is  given by
$$
J=
{\frac {\partial (y_1, \ldots, y_{n+1})}{\partial (x_1, \ldots, x_{n+1})}}
=
 \left ( {\begin{array}{ccccc}
 1 & 0 & \cdots & 0 & 0 \\
 0  & 1 & \cdots & 0 & 0 \\
 & & \vdots & &  \\
 0 & 0 & \cdots & 1 & 0\\
 - {\frac {y_{n+1}}{g}} g_{y_1} &  - {\frac {y_{n+1}}{g}} g_{y_2}
 &\cdots &  - {\frac {y_{n+1}}{g}} g_{y_n}
 & {\frac 1{\varepsilon g(y^{\ast})}}\\
\end{array}} \right).
$$
The determinant of $J$ is  $|J| =  {\frac 1{\varepsilon g(y^{\ast})}}$.
Let  $J^*$ be the transport of  $J$. Then we have
$$
JJ^*=
 \left ( {\begin{array}{ccccc}
 1 & 0 & \cdots & 0 & - {\frac {y_{n+1}}{g}} g_{y_1}  \\
 0  & 1 & \cdots & 0 &  - {\frac {y_{n+1}}{g}} g_{y_2} \\
 & & \vdots & &  \\
 0 & 0 & \cdots & 1 &   - {\frac {y_{n+1}}{g}} g_{y_n}\\
 - {\frac {y_{n+1}}{g}} g_{y_1} &  - {\frac {y_{n+1}}{g}} g_{y_2}
 &\cdots &  - {\frac {y_{n+1}}{g}} g_{y_n}
 & \qquad   \sum\limits_{i=1}^n   \left ( {\frac {y_{n+1}}{g}} g_{y_i}  \right )^2 +
  \left ( {\frac 1{\varepsilon g(y^{\ast})}} \right )^2 \\
\end{array}} \right).
$$
It follows from \cite{liu2010poisson}
 that the gradient operator and the  Laplace operator  in the original
variable $x\in {\mathcal{O}}_\varepsilon $ and  in the new variable
$y\in \mathcal{O}$
are related by
\[
\nabla_x \hat u(x)
=J^* \nabla _y u(y)
\quad \mbox{and} \quad
\Delta_x \hat u(x)
= |J| \text{div}_y  \left (|J|^{-1}  JJ^* \nabla_y   u(y) \right )
=  \frac{1}{g}\text{div}_y ( P_\varepsilon  u(y)),
\]
 where we denote by  $\hat u(x)=u(y)$,    $\nabla_x$   and
$\Delta_x$
are  the gradient operator and the  Laplace operator in
$x\in {\mathcal{O}}_\varepsilon $  respectively,
    $\text{div}_y $ and $\nabla_y$ are  the divergence operator
    and  the gradient operator  in $y \in \mathcal{O}$ respectively,
and $P_\varepsilon $ is the operator  given by
\[
P_\varepsilon  u (y)    = \left ( {\begin{array}{*{20}c}
   {gu_{y_1 }   - g_{y_1 } y_{n + 1} u_{y_{n + 1} }  }  \\
    \vdots   \\
   {gu_{y_n }  - g_{y_n } y_{n + 1} u_{y_{n + 1} }  }  \\
   { - \sum\limits_{i = 1}^n {y_{n + 1} g_{y_i } u_{y_i }  }  + \frac{1}{{\varepsilon
   ^2 g}}\left( {1 + \sum\limits_{i = 1}^n {\left( {\varepsilon y_{n + 1} g_{y_i } }
   \right)^2 } } \right)u_{y_{n + 1} }  }  \\
\end{array}} \right ).
\]

For $i=1,2$ and every $ k \in \N$, we will also write
$f(x, s)$, $G_i( x)$ and $\sigma_{i,k}$
as $f( x^\ast, x_{n+1}, s)$,  $G_i(x^\ast, x_{n+1})$ and $\sigma_{i,k}(x^\ast, x_{n+1})$
for $x=(x^\ast, x_{n+1})$, respectively.
For  $y = \left( {y^{\ast}  ,y_{n+1} } \right) \in \mathcal O$ and $s\in {\mathbb{R}}$,
we introduce

 \[
F_\varepsilon  \left( {y^{\ast}  ,y_{n+1} },s \right) = F\left(
 {y^{\ast} ,\varepsilon g\left( y^{\ast}  \right)y_{n+1} }, s \right),
 \qquad  F_0 \left( y^{\ast}, s\right) = F\left({y^{\ast} ,0},s \right),
\]
\[
f_\varepsilon  \left( {y^{\ast}  ,y_{n+1} },s \right) = f\left(
 {y^{\ast} ,\varepsilon g\left( y^{\ast}  \right)y_{n+1} },s \right),
 \qquad  f_0 \left( y^{\ast}, s\right) = f\left( {y^{\ast} ,0},s \right),
\]
\[G_{i,\varepsilon}  \left( {y^{\ast}  ,y_{n+1} } \right) = G_i\left(
 {y^{\ast} ,\varepsilon g\left( y^{\ast}  \right)y_{n+1} } \right),
 \qquad  G_{i,0} \left( y^{\ast}\right) = G_i\left( {y^{\ast} ,0}\right),
\]
and
\[
\sigma_{i,k,\varepsilon}  \left( {y^{\ast} ,y_{n+1} } \right) = \sigma_{i,k} \left(
 {y^{\ast} ,\varepsilon g\left( y^{\ast} \right)y_{n+1} } \right),
 \qquad \sigma_{i,k,0}  \left( {y^{\ast} } \right) = \sigma_{i,k} \left( {y^{\ast}, 0} \right).
 \]
Then   problem \eqref{aehu2}-\eqref{aehu3}  is equivalent to the following  system
\begin{equation}{\label{aeu1}}
\left\{ \begin{array}{l}
 du^\varepsilon -  ( {\frac 1g} \text{div}_y ( P_\varepsilon  u^\varepsilon ) -\lambda u^\varepsilon)dt+\alpha v^\varepsilon(t)dt
 = f_\varepsilon\left(y, u^\varepsilon \right) dt +G_{1,\varepsilon}(y)dt\\
 \quad \quad + \sum\limits_{k = 1}^\infty  {\left( {{\sigma _{1,k,\varepsilon}}\left( y \right) +
{\varpi_{1,k}}\left( {{u}^\varepsilon\left( t \right)} \right)}
   \right)d{W_k}\left( t \right),\quad y = \left( {y^{\ast}  ,y_{n+1} } \right) \in \mathcal O,\quad t > 0,} \\
   d{v}^\varepsilon\left( t \right)+\gamma{v}^\varepsilon\left( t \right)dt -\beta{u}^\varepsilon\left( t \right)dt
= G_{2,\varepsilon}(y)dt \\
\quad\quad+ \sum\limits_{k = 1}^\infty  {\left( {{{\sigma} _{2,k,\varepsilon}}\left( y \right) + {\varpi _{2,k}}
 \left( {{v}^\varepsilon\left( t \right)} \right)}
  \right)d{W_k}\left( t \right),\quad y  \in \mathcal O,\quad   t > 0},  \\
  P_\varepsilon  u^\varepsilon \cdot \nu = 0,\quad P_\varepsilon  v^\varepsilon \cdot \nu = 0,\quad y\in\partial \mathcal O , \\
 \end{array} \right.
\end{equation}
with  initial condition
\begin{equation}{\label{aeu2}}
u^\varepsilon(0,y)=\xi^\varepsilon_1(y)
={\hat \xi}^\varepsilon_1(T^{-1}_\varepsilon(y)),\quad v^\varepsilon(0,y)=\xi^\varepsilon_2(y)
={\hat \xi}^\varepsilon_2(T^{-1}_\varepsilon(y)),\quad y\in \mathcal O,
\end{equation}
where $\nu$ is the unit outward normal vector  to $\partial \mathcal O$.

Now we want to write
 equation  (\ref{aeu1})  as  an  abstract evolutionary equation.
 We first introduce  the inner product $\left( { \cdot , \cdot } \right)_{H_g(\mathcal O) }$
 on $L^2(\mathcal O)$ defined by
\[
\left( {u,v} \right)_{H_g(\mathcal O) }  = \int_{\mathcal O}
 {guvdy},\quad \text{for all}\,\, u,v\in L^2(\mathcal O)
\]
and denote by $H_g(\mathcal O)$ the space equipped with this inner product.
Since $g$  is a continuous function on $\overline{\mathcal Q}$ and satisfies (\ref{a1}),
one  can easily show  that $H_g(\mathcal O)$  is a Hilbert space with  norm
equivalent to the natural norm of $L^2(\mathcal O)$.

For  $0<\varepsilon\leq1$,
 we  introduce  a
 bilinear form $a_\varepsilon  \left( { \cdot , \cdot } \right)
$:$\,\,H^1 \left( \mathcal O  \right) \times H^1 \left( \mathcal O \right) \to {\mathbb{R}}$,
 given by
\begin{eqnarray}\label{a4.1}
a_\varepsilon  \left( {u,v} \right) =
\left (J^* \nabla_y u, \  J^*\nabla_y v \right ) _{H_g \left( \mathcal O \right)}
\quad \mbox{for} \ u, \ v \in H^1 \left( \mathcal O  \right),
 \end{eqnarray}
 where
 $$
 J^* \nabla_y u (y)
 =     \left( {u_{y_1 }  - \frac{{g_{y_1 } }}
{g}y_{n + 1} u_{y_{n + 1} } , \ldots ,u_{y_n }  - \frac{{g_{y_n } }}
{g}y_{n + 1} u_{y_{n + 1} } ,\frac{1}{{\varepsilon g}}u_{{y_{n + 1} } } } \right).
$$
Let $H_\varepsilon ^1(\mathcal O)$ be the space $H^1(\mathcal O)$ endowed with the norm
\begin{equation}\label{a4.2}
\| u \|_{H_\varepsilon ^1(\mathcal O) }  = \left( \|u\|^2_{H^1(\mathcal O)}    + \frac{1}{\varepsilon ^2 }
\| u _{y_{n+1}}\|^2_{L^2 (\mathcal O)}  \right)^{\frac{1}{2}}.
\end{equation}
We see that there exist positive constants
$\varepsilon_0$,  $\eta_1$ and $\eta_2$ such that
for all $0<\varepsilon<\varepsilon_0$ and   $u\in H^1(\mathcal O),$
\begin{equation}\label{4.1}
\eta_1\left\| u \right\|_{H_\varepsilon ^1(\mathcal O) }^2  \le a_\varepsilon  \left( {u,u} \right)
 + \left\| u \right\|_{L^2({\mathcal O})}^2 \le \eta_2\left\| u \right\|_{H_\varepsilon ^1(\mathcal O) }^2.
\end{equation}
Hereafter,  we fix the number
 $\varepsilon_0>0$
 such that \eqref{4.1} is fulfilled for all $\varepsilon \in (0, \varepsilon_0)$.

Denote by  $A_\varepsilon$
the  unbounded operator on $H_g(\mathcal O)$ with domain
$
D\left( {A_\varepsilon  } \right) = \left\{ {u \in H^2 \left( \mathcal O  \right),
P_\varepsilon  u  \cdot \nu = 0\,\, \text{on}\,\, \partial \mathcal O } \right\}
$  as  defined by
\[
A_\varepsilon  u =  - \frac{1}{g}\text{div}_y (P_\varepsilon  u),\quad  u\in D\left( {A_\varepsilon  } \right).
\]
Then we  have
\begin{equation}\label{aae4.1}
a_\varepsilon  \left( {u,v} \right) = \left( {A_\varepsilon  u,v} \right)_{H_g({\mathcal O}) },\quad
\forall \;u \in D\left( {A_\varepsilon  } \right),\forall\; v \in H^1(\mathcal O).
\end{equation}
By   $ A_\varepsilon$,
 problem    (\ref{aeu1})-(\ref{aeu2}) can be written  as
\begin{equation}\label{aeu3}
\left\{ \begin{array}{l}
 du^\varepsilon + (A_\varepsilon  u^\varepsilon+ \lambda u^\varepsilon)dt+\alpha v^\varepsilon (t)dt
 =  {f_\varepsilon\left(y, {u^\varepsilon} \right)}dt+G_{1,\varepsilon}(y)dt\\
  \quad \quad + \sum\limits_{k = 1}^\infty  {\left( {{\sigma _{1,k,\varepsilon}}\left( y\right) +
 {\varpi _{1,k}}\left( {{u}^\varepsilon\left( t \right)} \right)}
   \right)d{W_k}\left( t \right),\quad t > 0,} \\
      d{v}^\varepsilon\left( t \right)+\gamma{v}^\varepsilon\left( t \right)dt -\beta{u}^\varepsilon\left( t \right)dt
= G_{2,\varepsilon}(y)dt \\
\quad\quad+ \sum\limits_{k = 1}^\infty  {\left( {{{\sigma} _{2,k,\varepsilon}}\left( y \right) + {\varpi _{2,k}}
 \left( {{v}^\varepsilon\left( t \right)} \right)}
  \right)d{W_k}\left( t \right),\quad   t > 0},  \\
u^\varepsilon\left( {0} \right) =\xi^\varepsilon_1,\quad v^\varepsilon\left( {0} \right) =\xi^\varepsilon_2.  \\
 \end{array} \right.
\end{equation}

To reformulate   system (\ref{eu3})-(\ref{eu4}), we
  introduce  an  inner product $\left( { \cdot , \cdot } \right)_{H_g(\mathcal Q) }$
 on $L^2(\mathcal Q)$  as defined by
\[
\left( {u,v} \right)_{H_g(\mathcal Q) }
 = \int_{\mathcal Q}  {guvdy^{\ast} },\quad \text{for all}\,\, u,v\in L^2(\mathcal Q),
\]
and denote by $H_g(\mathcal Q)$ the space equipped with this inner product.
Let     $a_0 \left( { \cdot , \cdot } \right)
$:$\,\,H^1 \left( \mathcal Q\right) \times H^1 \left( \mathcal Q \right) \to {\mathbb{R}}$
be   		a bilinear form
 given by
\[
a_0 \left( {u,v} \right) = \int_{\mathcal Q} {g\nabla}  u\cdot\nabla v dy^{\ast}.
\]
Denote by $A_0$  the
  unbounded operator  on $H_g(\mathcal Q)$ with domain
$
D\left( {A_0  } \right) = \left\{ {u  \in H^2 \left( \mathcal Q  \right),
 \frac{\partial u}{\partial \nu_0} = 0\,\, \text{on}\,\, \partial \mathcal Q} \right\}
$ as  defined by
\[
A_0  u =  - \frac{1}{g}
\sum\limits_{i=1}^{n} {(gu_{y_i})_{y_i}}\quad u \in D\left( {A_0  } \right).
\]
Then we  have
\[
a_0  \left( {u,v} \right) = \left( {A_0  u,v} \right)_{H_g(\mathcal Q) } ,
\quad\forall\; u \in D\left( {A_0 } \right), \forall\; v \in H^1(\mathcal Q).
\]
By  $A_0$,    system (\ref{eu3})-(\ref{eu4}) can be written as
\begin{equation}\label{aeu4}
\left\{ \begin{array}{l}
 du^0 + (A_0  u^0 + \lambda u^0)dt +\alpha v^0(t)dt=   f_0\left(y^{\ast}, u^0
  \right) dt+G_{1,0}(y^\ast) dt\\
  \quad + \sum\limits_{k = 1}^\infty  {\left( {{\sigma _{1,k,0}}\left( y^*  \right) +
  {\varpi _{1,k}}\left( {{u}^0\left( t \right)} \right)}
   \right)d{W_k}\left( t \right),\quad t > 0,} \\
      d{v}^0\left( t \right)+\gamma{v}^0\left( t \right)dt -\beta{u}^0\left( t \right)dt
= G_{2,0}(y)dt \\
\quad\quad+ \sum\limits_{k = 1}^\infty  {\left( {{{\sigma} _{2,k,0}}\left( y \right) + {\varpi _{2,k}}
 \left( {{v}^0\left( t \right)} \right)}
  \right)d{W_k}\left( t \right),\quad   t > 0},  \\
 u^0\left( {0}\right) = \xi^0_1,\quad  v^0\left( {0}\right) = \xi^0_2.  \\
 \end{array} \right.
\end{equation}

Our main purpose  of the paper is to prove that systems \eqref{aeu3}
  and \eqref{aeu4} possess  invariant
measures ${\mu}^\varepsilon$ in $L^2(\mathcal {O})\times L^2(\mathcal {O})$
   and   invariant measures ${\mu}^0$
 in   $L^2(\mathcal Q)\times L^2(\mathcal Q)$, respectively.
 Furthermore  we will study  the convergence of
 ${\mu}^\varepsilon$ in some sense  as $\varepsilon \to 0$.

For a Banach space $X$, we  use
 $L^2_{\mathcal{F}_0}(X) $
 to
denote the space of all ${\mathcal F_0}$-measurable,
$X$-valued random variables $\varphi$
with $\E\|\varphi\|_{X}^2<\infty$,
where $\mathbb E$  means   the mathematical expectation. By  the arguments of  \cite[Theorem 6.1]{WGW21},
one can verify that if
\eqref{cs1}-\eqref{cf4} hold,
then  for any $\xi^\varepsilon=(\xi^\varepsilon_1, \xi^\varepsilon_2)  \in
L^2_{\mathcal{F}_0}( L^2(\mathcal {O})\times L^2(\mathcal {O}))$ (respectively, $\xi^0=(\xi^0_1, \xi^0_2)  \in
L^2_{\mathcal{F}_0}( L^2(\mathcal {Q})\times L^2(\mathcal {Q}) ))$,
system \eqref{aeu3} (respectively,  \eqref{aeu4}) has a unique solution
  in the   sense of Definition 2.1 in \cite{WGW21}, which is
  denoted by   $w^\varepsilon(t,\xi^\varepsilon)=(u^\varepsilon(t,\xi^\varepsilon_1),v^\varepsilon(t,\xi^\varepsilon_2))$
  or $w^\varepsilon(t)=(u^\varepsilon(t), v^\varepsilon(t))$
  (respectively, $w^0(t,\xi^0)=(u^0(t,\xi^0_1),v^0(t,\xi^0_2))$ or $w^0(t)=(u^0_1(t),v^0_1(t))$).

\section{Uniform Estimates}
\setcounter{equation}{0}

This section is devoted to
the  uniform estimates of the solutions of problem
\eqref{aeu3} and \eqref{aeu4} which are needed to show the
existence and limiting behavior of invariant measures.

\begin{lem}\label{Tsb2}
Suppose \eqref{cs1}-\eqref{La}  hold.
Then
for every $R>0$,
there exists $M_1=M_1(R)>0$ and $M_2>0$, independent of $R$,
such that
 for all   $t\geq 0$ and  $0<\varepsilon < \varepsilon_0$, the solution $(u^\varepsilon,v^\varepsilon)$
 of \eqref{aeu3} satisfies
\begin{align} \label{es2}
\int_{0}^t {\E\left( {\left\| {u^\varepsilon  \left( s \right)}
 \right\|_{H_\varepsilon ^1 \left( \calo \right)}^2+\left\| v^\varepsilon\left( t \right)\right\|_{L^2(\calo)}^2 } \right)} ds \le M_1+M_2t,
\end{align}
when $\E \left (\|\xi^\varepsilon_1\|^2_{L^2
  \left( \calo \right)}+\|\xi^\varepsilon_2\|^2_{L^2
  \left( \calo \right)}
  \right ) \le R$.
\end{lem}

\begin{proof}
 By  \eqref{aeu3} and Ito's formula, we get for $t\geq 0$,
\begin{align*}
\begin{split}
&(\beta \left\| {u^\varepsilon\left( t \right)} \right\|_{H_g \left( \calo \right)}^2
+\alpha \left\| {v^\varepsilon\left( t \right)} \right\|_{H_g \left( \calo \right)}^2)
  + 2\beta\int_0^t {a_\varepsilon
  \left( {u^\varepsilon\left( s \right),u^\varepsilon\left( s \right)} \right)} ds \\
   &\quad+ 2\beta\lambda \int_0^t {\left\|
   {u^\varepsilon\left( s \right)} \right\|_{H_g \left( \calo \right)}^2 ds} + 2\alpha\gamma \int_0^t {\left\|
   {v^\varepsilon\left( s \right)} \right\|_{H_g \left( \calo \right)}^2 ds}  \\
 & =\beta \left\| \xi^\varepsilon_1  \right\|_{H_g \left( \calo  \right)}^2
 +\alpha \left\| \xi^\varepsilon_2  \right\|_{H_g \left( \calo  \right)}^2
  + 2\beta\int_0^t {\left( {f_\varepsilon
   \left( {\cdot,u^\varepsilon\left( s \right)} \right),u^\varepsilon\left( s \right)} \right)} _{H_g \left( \calo  \right)} ds\\
  &\quad + 2\beta\int_0^t {\left( {G_{1,\varepsilon}   ,u^\varepsilon\left( s \right)} \right)} _{H_g \left( \calo \right)} ds
  + 2\alpha\int_0^t {\left( {G_{2,\varepsilon}   ,v^\varepsilon\left( s \right)} \right)} _{H_g \left( \calo \right)} ds \\
  &\quad+ \beta\sum\limits_{k = 1}^\infty
    {\int_0^t {\left\| {\sigma _{1,k,\varepsilon }
   + \varpi _{1,k} \left( {u^\varepsilon\left( s \right)} \right)} \right\|_{H_g \left( \calo  \right)}^2 } } ds
   + \alpha\sum\limits_{k = 1}^\infty
    {\int_0^t {\left\| {\sigma _{2,k,\varepsilon }
   + \varpi _{2,k} \left( {v^\varepsilon\left( s \right)} \right)} \right\|_{H_g \left( \calo  \right)}^2 } } ds \\
  &\quad +2\beta\sum\limits_{k = 1}^\infty  {\int_0^t
  {\left( {\sigma _{1,k,\varepsilon }
  + \varpi _{1,k} \left( {u^\varepsilon\left( s \right)} \right),
  u^\varepsilon\left( s \right)}
  \right)_{H_g \left( \calo  \right)}} } dW_k \left( s \right)\\
  &\quad+ 2\alpha\sum\limits_{k = 1}^\infty  {\int_0^t
  {\left( {\sigma _{2,k,\varepsilon }
  + \varpi _{2,k} \left( {v^\varepsilon\left( s \right)} \right),
  v^\varepsilon\left( s \right)}
  \right)_{H_g \left( \calo  \right)}} } dW_k \left( s \right),
  \end{split}
 \end{align*}
 and hence
 \begin{align*}
\begin{split}
&
\E\left(
 \beta\left\| {u^\varepsilon\left( t \right)} \right\|_{H_g \left( \calo \right)}^2+
 \alpha\left\| {v^\varepsilon\left( t \right)} \right\|_{H_g \left( \calo \right)}^2
 \right )
   + 2\beta  \E\left(
   \int_0^t {a_\varepsilon
  \left( {u^\varepsilon\left( s \right),u^\varepsilon\left( s \right)}
  \right)} ds
  \right )\\
 &\quad + 2\beta\lambda  \E\left({\int_0^t
 \left\|
   {u^\varepsilon\left( s \right)} \right\|
   _{H_g \left( \calo \right)}^2 ds}
   \right ) + 2\alpha\gamma \E\left({\int_0^t
 \left\|
   {v^\varepsilon\left( s \right)} \right\|
   _{H_g \left( \calo \right)}^2 ds}
   \right ) \\
 & =
 \E\left(
 \beta\left\| \xi^\varepsilon_1  \right\|_{H_g \left( \calo  \right)}^2
 +\alpha\left\| \xi^\varepsilon_2  \right\|_{H_g \left( \calo  \right)}^2
 \right )
   + 2\beta
   \E\left(
   \int_0^t {\left( {f_\varepsilon
   \left( {\cdot,u^\varepsilon\left( s \right)} \right),
   u^\varepsilon\left( s \right)} \right)} _{H_g \left( \calo  \right)} ds
   \right )\\
  &\quad + 2\beta  \E\left(
   \int_0^t {\left( {G_{1,\varepsilon}  ,
   u^\varepsilon\left( s \right)} \right)} _{H_g \left( \calo \right)} ds
   \right )+ 2\alpha  \E\left(
   \int_0^t {\left( {G_{2,\varepsilon}  ,
   v^\varepsilon\left( s \right)} \right)} _{H_g \left( \calo \right)} ds
   \right )\\
  &\quad+ \beta\sum\limits_{k = 1}^\infty
   \int_0^t
    \E\left(
     {\left\| {\sigma _{1,k,\varepsilon }
   + \varpi _{1,k} \left( {u^\varepsilon\left( s \right)} \right)}
    \right\|_{H_g \left( \calo  \right)}^2 }
    \right ) ds+ \alpha\sum\limits_{k = 1}^\infty
   \int_0^t
    \E\left(
     {\left\| {\sigma _{2,k,\varepsilon }
   + \varpi _{2,k} \left( {v^\varepsilon\left( s \right)} \right)}
    \right\|_{H_g \left( \calo  \right)}^2 }
    \right ) ds.
  \end{split}
 \end{align*}
 Consequently, we have for $t\ge 0$,
 \begin{align}\label{sb1}
\begin{split}
&
{\frac d{dt}}
\E\left(
 \beta\left\| {u^\varepsilon\left( t \right)} \right\|_{H_g \left( \calo \right)}^2
 +\alpha \left\| {v^\varepsilon\left( t \right)} \right\|_{H_g \left( \calo \right)}^2
 \right )
   + 2\beta  \E\left(  {a_\varepsilon
  \left( {u^\varepsilon\left( t \right),u^\varepsilon\left( t \right)}
  \right)}
  \right )\\
 &\quad + 2\beta\lambda
  \E\left(
  {\left\|
   {u^\varepsilon\left( t \right)} \right\|
   _{H_g \left( \calo \right)}^2 }
   \right ) + 2\alpha\gamma
  \E\left(
  {\left\|
   {v^\varepsilon\left( t \right)} \right\|
   _{H_g \left( \calo \right)}^2 }
   \right )\\
 & =   2\beta
   \E\left(
    {\left( {f_\varepsilon
   \left( {\cdot ,u^\varepsilon\left(t \right)} \right),
   u^\varepsilon\left( t \right)} \right)} _{H_g \left( \calo  \right)}
   \right )
   + 2\beta
   \E\left(  {\left( {G_{1,\varepsilon}  ,
   u^\varepsilon\left( t \right)} \right)} _{H_g \left( \calo \right)}
   \right )+ 2\alpha
   \E\left(  {\left( {G_{2,\varepsilon}  ,
   u^\varepsilon\left( t \right)} \right)} _{H_g \left( \calo \right)}
   \right )\\
  &\quad+\beta \sum\limits_{k = 1}^\infty
    \E\left(
     {\left\| {\sigma _{1,k,\varepsilon }
   + \varpi _{1,k} \left( {u^\varepsilon\left( t\right)} \right)}
    \right\|_{H_g \left( \calo  \right)}^2 }
    \right ) + \alpha\sum\limits_{k = 1}^\infty
    \E\left(
     {\left\| {\sigma _{2,k,\varepsilon }
   + \varpi _{2,k} \left( {v^\varepsilon\left( t\right)} \right)}
    \right\|_{H_g \left( \calo  \right)}^2 }
    \right )  .
  \end{split}
 \end{align}

For the second  term on the right-hand side
of \eqref{sb1}, by  \eqref{a1} and \eqref{c3.1}  we obtain
\begin{align}\label{sb2}
\begin{split}
 &2\beta
  {\left( {f_\varepsilon  \left( {\cdot,u^\varepsilon\left( t
   \right)} \right),u^\varepsilon\left( s \right)}
  \right)_{H_g \left( \calo \right)} }
    = 2\beta  {\int_{\calo} {gf_\varepsilon
    \left( {y,u^\varepsilon\left( t \right)} \right)}
     u^\varepsilon\left( t \right)dy }  \\
 & \le  - 2\beta\alpha _1
  {\int_{\calo} {g\left| {u^\varepsilon\left( t \right)} \right|^p dy} }
   + 2\beta
    {\int_{\calo} {g\psi _1 \left( {y^ *  ,\varepsilon g\left( {y^ *  }
    \right)y_{n + 1} } \right)dy}  }  \\
 & \le  -2\beta \alpha _1 \underline g
  {\int_{\calo} {\left| {u^\varepsilon\left( t \right)} \right|^p dy}  }
  +2\beta \overline g |\calo| \left\| {\psi _1 }
  \right\|_{L^\infty  \left( {\widetilde {\calo}} \right)} ,
  \end{split}
 \end{align}
where $|\calo|$ is the Lebesgue measure of $\calo$.
 For the second and third  term on the right-hand side of \eqref{sb1}, we have
\begin{align}\label{sb3}
\begin{split}
 &2\beta
  {\left( {G_{1,\varepsilon}   ,u^\varepsilon\left( t
   \right)} \right)} _{H_g \left( \calo \right)}+2\alpha
  {\left( {G_{2,\varepsilon }  ,v^\varepsilon\left( t
   \right)} \right)} _{H_g \left( \calo \right)}\\
  &\le2\beta   {\left\| {G_{1,\varepsilon }  } \right\|_{H_g
   \left( \calo \right)}
  \left\| {u^\varepsilon\left( s \right)} \right\|}
   _{H_g \left( \calo \right)}+2\alpha
   {\left\| {G_{2,\varepsilon}   } \right\|_{H_g
   \left( \calo \right)}
  \left\| {v^\varepsilon\left( s \right)} \right\|}
   _{H_g \left( \calo \right)}  \\
 & \le {\lambda}
  ({\beta\left\| {u^\varepsilon\left(t \right)}
  \right\|_{H_g \left( \calo \right)}^2+\alpha\left\| {v^\varepsilon\left(t \right)}
  \right\|_{H_g \left( \calo \right)}^2 })
  + \frac{1}{{\lambda }}
 ({\beta\left\| {G_{1,\varepsilon}   }
   \right\|_{H_g \left( \calo \right)}^2 }+{\alpha\left\| {G_{2,\varepsilon}   }
   \right\|_{H_g \left( \calo \right)}^2 })\\
 & \le {\lambda}
  ({\beta\left\| {u^\varepsilon\left(t \right)}
  \right\|_{H_g \left( \calo \right)}^2+\alpha\left\| {v^\varepsilon\left(t \right)}
  \right\|_{H_g \left( \calo \right)}^2 })
  + \frac{1}{{\lambda }}\overline g |\calo|(\beta \left\|
   {G_1} \right\|_{L^\infty  \left( {\widetilde \calo} \right)}^2+\alpha\left\|
   {G_2} \right\|_{L^\infty  \left( {\widetilde \calo} \right)}^2 ) .
  \end{split}
 \end{align}
For the last two terms on the right-hand
side of \eqref{sb1}, we have from \eqref{cv1}
\begin{align}\label{sb4}
\begin{split}
 &\beta\sum\limits_{k = 1}^\infty
   {  {\left\| {\sigma _{1,k,\varepsilon }
 + \varpi _{1,k} \left( {u^\varepsilon\left( t \right)} \right)}
  \right\|_{H_g \left( \calo \right)}^2 } } +\alpha\sum\limits_{k = 1}^\infty
   {  {\left\| {\sigma _{2,k,\varepsilon }
 + \varpi _{2,k} \left( {v^\varepsilon\left( t \right)} \right)}
  \right\|_{H_g \left( \calo \right)}^2 } }  \\
 & \le 2\beta\sum\limits_{k = 1}^\infty  {  {\left\|
  {\sigma _{1,k,\varepsilon }  }
  \right\|_{H_g \left( \calo \right)}^2 } }
    +2\alpha\sum\limits_{k = 1}^\infty  {  {\left\|
  {\sigma _{2,k,\varepsilon }  }
  \right\|_{H_g \left( \calo \right)}^2 } } \\
 &\quad + 2\beta\sum\limits_{k = 1}^\infty  {
   {\left\| {\varpi _{1,k} \left( {u^\varepsilon\left( t \right)}
    \right)} \right\|_{H_g \left( \calo \right)}^2 } }
    + 2\alpha\sum\limits_{k = 1}^\infty  {
   {\left\| {\varpi _{2,k} \left( {v^\varepsilon\left( t \right)}
    \right)} \right\|_{H_g \left( \calo \right)}^2 } }  \\
  &\le 2
  \overline g |\calo|( \beta\sum\limits_{k = 1}^\infty  {\left\|
  {\sigma _{1,k} } \right\|_{L^\infty
   \left( {\widetilde \calo} \right)}^2 }+\alpha\sum\limits_{k = 1}^\infty  {\left\|
  {\sigma _{2,k} } \right\|_{L^\infty
   \left( {\widetilde \calo} \right)}^2 })\\
 & \quad  +2\beta  \sum\limits_{k = 1}^\infty
     { {\left( {\left\| {\beta _{1,k}
      + \gamma _{1,k} \left| {u^\varepsilon\left( t \right)} \right|}
      \right\|_{H_g \left( \calo \right)}^2 } \right)} }+ 2 \alpha\sum\limits_{k = 1}^\infty
     { {\left( {\left\| {\beta _{2,k}
      + \gamma _{2,k} \left| {v^\varepsilon\left( t \right)} \right|}
      \right\|_{H_g \left( \calo \right)}^2 } \right)} }   \\
  &\le 2
  \overline g |\calo|( \beta\sum\limits_{k = 1}^\infty  {\left\|
  {\sigma _{1,k} } \right\|_{L^\infty
   \left( {\widetilde \calo} \right)}^2 }+\alpha\sum\limits_{k = 1}^\infty  {\left\|
  {\sigma _{2,k} } \right\|_{L^\infty
   \left( {\widetilde \calo} \right)}^2 })\\
  &\quad + 4\overline g |\calo|
  ( \beta\sum\limits_{k = 1}^\infty
    {\beta _{1,k}^2 }+\alpha\sum\limits_{k = 1}^\infty
    {\beta _{2,k}^2 })
     + 4 \sum\limits_{k = 1}^\infty  {(\gamma _{1,k}^2+\gamma _{2,k}^2)
    {\left( {\beta\left\| {u^\varepsilon\left( t \right)}
     \right\|_{H_g \left( \calo \right)}^2+\alpha\left\| {v^\varepsilon\left( t \right)}
     \right\|_{H_g \left( \calo \right)}^2 } \right)} } .
 \end{split}
 \end{align}
 It follows from   \eqref{sb1}-\eqref{sb4}
 that for all $t\ge 0$,
\begin{align}\label{sb5}
\begin{split}
&
{\frac {d}{dt}}
\E\left( {\beta\left\| {u^\varepsilon\left( t \right)}
\right\|_{H_g \left( \calo \right)}^2+\alpha\left\| {v^\varepsilon\left( t \right)}
\right\|_{H_g \left( \calo \right)}^2 } \right)\\
&\quad+( \lambda-4 \sum\limits_{k = 1}^\infty  (\gamma _{1,k}^2+\gamma _{2,k}^2))\E
\left( {\beta\left\| {u^\varepsilon\left( t \right)}
\right\|_{H_g \left( \calo \right)}^2+\alpha\left\| {v^\varepsilon\left( t \right)}
\right\|_{H_g \left( \calo \right)}^2 } \right)\\
&\quad +
2\beta{\E\left( {a_\varepsilon  \left( {u^\varepsilon\left( t \right),
u^\varepsilon\left( t \right)} \right)} \right)}+
2\beta\alpha _1 \underline g
 {\E\left(\left\| {u^\varepsilon\left( t
  \right)} \right\|_{L^p \left( \calo\right)}^p \right)}
  \le  c_1 ,
 \end{split}
 \end{align}
where $c_1$ is a positive constant independent of $\varepsilon$ and $\xi^\varepsilon$.
Hence  integrating \eqref{sb5} on $(0,t)$, by \eqref{La}  we obtains  the inequality \eqref{es2}.
This completes  the proof.
\end{proof}

We derive    the
uniform estimates of solutions in $H_\varepsilon^1(\mathcal O)\times H_\varepsilon^1(\mathcal O).$

\begin{lem}\label{Tsb4}
Suppose \eqref{cs1}-\eqref{La}  hold.
  Then
for every $R>0$,
there exists $M_1=M_1(R)>0$ and $M_2>0$, independent of $R$,
such that for  all
$t\geq 0 $ and
  $0<\varepsilon < \varepsilon_0$,
   the solution  $(u^\varepsilon,v^\varepsilon)$
   of \eqref{aeu3}   satisfies
\[
\int_{0}^t {\E\left( {\left\| {u^\varepsilon  \left( s \right)}
 \right\|_{H_\varepsilon ^1 \left( \calo \right)}^2+ } \left\| {v^\varepsilon  \left( s \right)}
 \right\|_{H_\varepsilon ^1 \left( \calo \right)}^2\right)} ds \le M_1+M_2t,
\]
when $\E \left (\|\xi^\varepsilon_1\|^2_{L^2
  \left( \calo \right)}+\|\xi^\varepsilon_2\|^2_{H^1_\varepsilon
  \left( \calo \right)}
  \right ) \le R$.
\end{lem}

\begin{proof}
By Ito's formula, we get for $t\geq 0$,
\begin{align}\label{tu1}
\begin{split}
 &a_\varepsilon  \left( {v^\varepsilon\left( t \right),v^\varepsilon\left( t \right)} \right)
    + 2\gamma \int_0^t {a_\varepsilon  \left( {v^\varepsilon\left( s \right),v^\varepsilon\left( s \right)}
     \right)  ds}  \\
 & = a_\varepsilon  \left( {\xi^\varepsilon_2,\xi^\varepsilon_2} \right)
 + 2\beta\int_0^t {\left( {u^\varepsilon(s) ,A_\varepsilon
    v^\varepsilon\left( s \right)} \right)_{H_g \left( \calo \right)} ds} + 2\int_0^t {\left( {G_{2,\varepsilon} ,A_\varepsilon
    v^\varepsilon\left( s \right)} \right)_{H_g \left( \calo \right)} ds}   \\
 &\quad + \sum\limits_{k = 1}^\infty  {\int_0^t {a_\varepsilon
   \left( {\sigma _{2,k,\varepsilon }
  +\varpi_{2,k} \left( {v^\varepsilon\left( s \right)}
   \right),\sigma _{2,k,\varepsilon }
   + \varpi _{2,k} \left( {v^\varepsilon\left( s \right)} \right)} \right)} } ds \\
  &\quad+ 2\sum\limits_{k = 1}^\infty
   {\int_0^t {\left( {\sigma _{2,k,\varepsilon }
    +
 \varpi _{2,k} \left( {v^\varepsilon\left( s \right)} \right),A_\varepsilon
   v^\varepsilon\left( s \right)} \right)_{H_g \left( \calo \right)}} } dW_k \left( s \right).
 \end{split}
\end{align}

We first estimate the second term
on the right-hand side of  (\ref{tu1}). We have
\begin{align}\label{tu2}
\begin{split}
 &2\beta \int_0^t {\left( {u^\varepsilon  \left( s \right),A_\varepsilon  v^\varepsilon  \left( s \right)} \right)} ds
  = 2\beta \int_0^t {a_\varepsilon  \left( {u^\varepsilon  \left( s \right),v^\varepsilon  \left( s \right)} \right)} ds \\
 & \le \frac{\gamma }{2}\int_0^t {a_\varepsilon  \left( {v^\varepsilon
 \left( s \right),v^\varepsilon  \left( s \right)} \right)} ds + \frac{2}{\gamma }\beta ^2 \int_0^t {a_\varepsilon
  \left( {u^\varepsilon  \left( s \right),u^\varepsilon  \left( s \right)} \right)} ds.
 \end{split}
\end{align}
On the other hand, the third term on the right-hand side of (\ref{tu1}) is bounded by
\begin{align}\label{tu3}
\begin{split}
 &2 \int_0^t {\left( {G_{2,\varepsilon } ,A_\varepsilon  v^\varepsilon  \left( s \right)} \right)} ds
 = 2 \int_0^t {a_\varepsilon  \left( {G_{2,\varepsilon} \left( s \right),v^\varepsilon  \left( s \right)} \right)} ds \\
 & \le \frac{\gamma }{2}\int_0^t {a_\varepsilon  \left( {v^\varepsilon  \left( s \right),v^\varepsilon
   \left( s \right)} \right)} ds + \frac{2}{\gamma } \int_0^t {a_\varepsilon
    \left( {G_{2,\varepsilon } ,G_{2,\varepsilon } } \right)} ds.
 \end{split}
\end{align}
For the  fourth term on the right-hand side of (\ref{tu1}), by
the similar arguments as that in Lemma 3.3 in \cite{li2017limiting} we have
\begin{align}\label{tu4}
\begin{split}
 &\sum\limits_{k = 1}^\infty  {\int_0^t {a_\varepsilon
  \left( {\sigma _{2,k,\varepsilon }
 + \varpi _{2,k} \left( {v^\varepsilon\left( s \right)} \right),
 \sigma _{2,k,\varepsilon }
 + \varpi_{2,k} \left( {v^\varepsilon\left( s \right)} \right)} \right)ds} }  \\
 & \le 2 \sum\limits_{k = 1}^\infty
   {\int_0^t {\left( {a_\varepsilon
  \left(
   {\varpi_{2,k} \left( {v^\varepsilon\left( s \right)} \right)
   ,\varpi _{2,k} \left( {v^\varepsilon\left( s \right)} \right)} \right)
   +  a_\varepsilon  \left( {\sigma _{2,k,\varepsilon }
    ,\sigma _{2,k,\varepsilon } } \right)}
    \right )
    ds} }  \\
  &\le 2 \sum\limits_{k = 1}^\infty
   {  L_{2,k} ^2 } \int_0^t {a_\varepsilon
    \left( {v^\varepsilon\left( s \right),
    v^\varepsilon\left( s \right)} \right)ds}  +
    \overline g |\calo|
    \sum\limits_{k = 1}^\infty
     {\left\| {\sigma_{2,k}^{*}} \right\|_{L^\infty  \left( {\widetilde \calo} \right)}^2 }t.
 \end{split}
\end{align}

By (\ref{tu1})-(\ref{tu4})   we get for $t>0$,
\begin{align}\label{tu5}
\begin{split}
 &\E\left(a_\varepsilon  \left( {v^\varepsilon\left( t \right),v^\varepsilon\left( t \right)} \right)\right)
    + (\gamma-2 \sum\limits_{k = 1}^\infty
   {  L_{2,k} ^2 })\E\left( \int_0^t {a_\varepsilon  \left( {v^\varepsilon\left( s \right),v^\varepsilon\left( s \right)}
     \right)  ds}\right)  \\
 & \leq\E\left( a_\varepsilon  \left( {\xi^\varepsilon_2,\xi^\varepsilon_2} \right)\right)
 + \frac{2}{\gamma }\beta ^2 \int_0^t {a_\varepsilon
  \left( {u^\varepsilon  \left( s \right),u^\varepsilon  \left( s \right)} \right)} ds
  +\frac{2}{\gamma } \int_0^t {a_\varepsilon
    \left( {G_{2,\varepsilon } ,G_{2,\varepsilon } } \right)} ds\\
    &\quad+    \overline g |\calo|
    \sum\limits_{k = 1}^\infty
     {\left\| {\sigma_{2,k}^{*}} \right\|_{L^\infty  \left( {\widetilde \calo} \right)}^2 }t,
 \end{split}
\end{align}
which together with \eqref{La} and  Lemma \ref{Tsb2} completes the proof.
\end{proof}

Similar to Lemma \ref{Tsb4}, we  have
the following estimates on the solutions
of \eqref{aeu4}.

\begin{lem}\label{eiv2}
  Suppose \eqref{cs1}-\eqref{La}  hold.
    Then
for every $R>0$,
there exists $M_1=M_1(R)>0$ and $M_2>0$, independent of $R$,
such that for  all
$t\geq 0 $,
   the solution  $(u^0,v^0)$
   of \eqref{aeu4}   satisfies
\[
\int_{0}^t {\E\left( {\left\| {u^0  ( s)}
 \right\|_{H^1 \left( \mathcal Q \right)}^2+\left\| {v^0  ( s)}
 \right\|_{H^1 \left( \mathcal Q \right)}^2 } \right)} ds \le M_1+M_2t
\]
when $\E \left (
\|\xi^0_1\|^2_{L^2
  \left(  \mathcal Q \right)}+\|\xi^0_2\|^2_{H^1
  \left(  \mathcal Q \right)}
  \right ) \le R$.
\end{lem}

\section{Existence of Invariant Measures}
\setcounter{equation}{0}

This section is devoted to
  the existence of invariant measures
of \eqref{aeu3} and \eqref{aeu4} in
 $L^2(\calo)\times L^2(\calo)$ and $L^2(\mathcal Q)\times L^2(\mathcal Q)$, respectively.
  Notice that for any initial time $t_0\geq 0$ and any
$\xi^\varepsilon=(\xi^\varepsilon_1, \xi^\varepsilon_2)  \in L^2_{\calf_{t_0}}( L^2(\calo)\times L^2(\calo) )$, system
\eqref{aeu3} has a unique solution defined for $
t \in \left[ {t_0,\infty } \right)$, which
 is  written as  $(u^\varepsilon(t,t_0,\xi^\varepsilon_1), v^\varepsilon(t,t_0,\xi^\varepsilon_2))$
 hereafter.

As usual, if $\phi :L^2(\calo)\times L^2(\calo) \to \R
$ is a bounded Borel function,
then for $0\leq r\leq t$ and $\xi^\varepsilon  \in L^2(\calo)\times L^2(\calo)$,   we  set
\[
\left( {p_{r,t}^\varepsilon \phi } \right)\left( \xi^\varepsilon  \right)
= \E\left( {\phi \left( {u^\varepsilon\left( {t,r,\xi^\varepsilon_1 } \right),
v^\varepsilon\left( {t,r,\xi^\varepsilon_2 } \right)} \right)} \right),
\]
and
\[
p^\varepsilon\left( {r,\xi^\varepsilon ;t,\Gamma } \right) = \left( {p_{r,t}^\varepsilon 1_\Gamma  } \right)
\left( \xi^\varepsilon  \right)  ,
\]
where  $
\Gamma  \in \mathcal B\left( L^2(\calo)\times L^2(\calo)\right)$
 and
 $1_{\Gamma}$ is the characteristic function of $\Gamma$.
We also  write  the  operator $p_{0,t}^\varepsilon$
 as $p_t^\varepsilon$.
 Recall that
a probability measure $\nu$ on $L^2(\calo)\times L^2(\calo)$
is   invariant  for \eqref{aeu3} if
\[
\int_{L^2(\calo)\times L^2(\calo)} {\left( {p_{t}^\varepsilon \phi } \right)
\left( \xi  \right)d\nu \left( \xi  \right)}  = \int_{L^2(\calo)\times L^2(\calo)}
 {\phi \left( \xi  \right)d\nu \left( \xi  \right)},\quad
 \forall \  t\geq0.
\]

The following
  properties of   $
\left\{ {p_{r,t}^\varepsilon } \right\}_{0 \le r \le t} $
are standard  and the proof is  omitted.

\begin{lem}\label{markovp1}
 If \eqref{cs1}-\eqref{La} hold, then

$(i)$ The family $\left\{ {p_{r,t}^\varepsilon } \right\}_{0 \le r \le t} $ is Feller;
 that is,
 for any ${0 \le r \le t}$, the function $
p_{r,t}^\varepsilon \phi :L^2(\calo)\times L^2(\calo) \to \R
$ is    bounded and continuous if  so is
   $\phi $.

$(ii)$ The family $\left\{ {p_{r,t}^\varepsilon } \right\}_{0 \le r \le t} $
is homogeneous:  for any $0 \le r \le t$,
\[
p^\varepsilon\left( {r,\xi ;t, \cdot } \right) = p^\varepsilon\left( {0,\xi ;t - r, \cdot } \right),
\quad\forall \xi  \in L^2(\calo)\times L^2(\calo).
\]

$(iii)$   For every $r\geq 0$ and $
\xi  \in L^2(\calo)\times L^2(\calo)$, the process $
\left\{ {u^\varepsilon \left( {t,r,\xi^\varepsilon } \right)} \right\}_{t \ge r}$
 is a $L^2(\calo)\times L^2(\calo)$-valued Markov
process.
\end{lem}

Now, we establish   the existence of invariant measures
for problem \eqref{aeu3} on $L^2(\calo)$.

\begin{thm}\label{Tie1}
If  \eqref{cs1}-\eqref{La} hold, then
for every  $0<\varepsilon < \varepsilon_0$,
problem \eqref{aeu3} has an invariant
measure on $L^2(\calo)\times L^2(\calo)$.
\end{thm}

\begin{proof}
We will
  apply Krylov-Bogolyubov's method
  to prove the existence of invariant measures.
  Given  $n\in \N$,  define  a probability measure $\mu_n^\varepsilon$
  by
\begin{equation}\label{ie1}
\mu _n^\varepsilon  = \frac{1}{n}\int_0^n {p^\varepsilon\left( {0,(0,0);t, \cdot } \right)} dt.
\end{equation}
Next, we prove  that
the sequence $\left\{ {\mu _n^\varepsilon } \right\}_{n = 1}^\infty$ is
 tight on $L^2(\calo)\times L^2(\calo)$. By Lemma \ref{Tsb4} we see that there exists $C_1 >0$
 such that for all $t\geq 0$,
 \[
\int_{0}^t {\E\left( {\left\| {u^\varepsilon  \left( s,0 \right)}
 \right\|_{H_\varepsilon ^1 \left( \calo \right)}^2+\left\| {v^\varepsilon  \left( s,0 \right)}
 \right\|_{H_\varepsilon ^1 \left( \calo \right)}^2 } \right)} ds \le \frac{1}{2}C_1+\frac{1}{2}C_1t,
\]
 and hence for all $k\in \N$,
 \[
\frac{1}{k}\int_{0}^k {\E\left( {\left\| {u^\varepsilon  \left( s \right)}
 \right\|_{H_\varepsilon ^1 \left( \calo \right)}^2+\left\| {v^\varepsilon  \left( s \right)}
 \right\|_{H_\varepsilon ^1 \left( \calo \right)}^2 } \right)} ds \le C_1.
\]
For any $\delta>0$, there exists a $M=M(\delta)>0$ such that $\frac{C_1}{M}<\delta$. Define
\[
Y_\varepsilon ^\delta   = \left\{ {\left( {u,v} \right) \in H^1 \left( \calo \right)
\times H^1 \left( \calo \right)|\left\| u \right\|_{H_\varepsilon ^1 \left( \calo \right)}^2
 + \left\| v \right\|_{H_\varepsilon ^1 \left( \calo \right)}^2  \le M(\delta)} \right\}.
\]
Then $Y_\varepsilon ^\delta$ is a precompact in $L^2(\calo)\times L^2(\calo)$.
 By Chebyshev's inequality, we get
 \[\mu _n^\varepsilon(Y_\varepsilon ^\delta)\geq 1-\frac{\frac{1}{n}\int_{0}^n {\E\left( {\left\| {u^\varepsilon  \left( s,0 \right)}
 \right\|_{H_\varepsilon ^1 \left( \calo \right)}^2+\left\| {v^\varepsilon  \left( s,0 \right)}
 \right\|_{H_\varepsilon ^1 \left( \calo \right)}^2 } \right)ds}}{M}>1-\delta,\]
and hence the sequence $\left\{ {\mu _n^\varepsilon } \right\}_{n = 1}^\infty$ is
 tight on $L^2(\calo)\times L^2(\calo)$
 Therefore,
 there exists a probability measure $\mu^\varepsilon$ on $L^2(\calo)\times L^2(\calo)$
 and a    subsequence (which is still denoted by
 $\left\{ {\mu _n^\varepsilon } \right\}_{n = 1}^\infty$) such that
\begin{equation}\label{ie2}
\mu _n^\varepsilon  \to \mu^\varepsilon ,\quad \text{as}\quad n \to \infty .
\end{equation}
Then
by \eqref{ie1}-\eqref{ie2}  and Lemma \ref{markovp1}, one may verify that
$\mu^\varepsilon$ is an invariant measure of problem
\eqref{aeu3}, which completes the proof.
 \end{proof}

Analogous results also hold  for
the solutions of (\ref{aeu4}). In particular, we have:

\begin{thm}\label{Tie2}
 If  \eqref{cs1}-\eqref{La} hold, then
 problem \eqref{aeu4} has an invariant
measure on $L^2(\mathcal Q)\times L^2(\mathcal Q)$.
\end{thm}

\section{Uniqueness  of Invariant Measures}
\setcounter{equation}{0}

In this section, under certain conditions,  we prove that the
invariant measures is unique.

We assume that
\begin{align}\label{uc0}
\overline\lambda>\varrho_1+\frac{1}{2}\sum\limits_{k = 1}^\infty  ( L_{1,k}^2+ L_{2,k}^2).
\end{align}
The $\lambda$ can be chosen to satisfy
\[\varrho_1+\frac{1}{2}\sum\limits_{k = 1}^\infty  ( L_{1,k}^2+ L_{2,k}^2)<\lambda<\overline\lambda.\]

\begin{lem}\label{Lscu}
Suppose \eqref{cs1}-\eqref{La} and \eqref{uc0} hold.  If $
\xi^\varepsilon, \psi^\varepsilon  \in L^2_{\calf_0} \left( {L^2(\calo)\times L^2(\calo)} \right)$, then    for all
$0<\varepsilon< \varepsilon_0$, there exists a constant $\varrho>0$ such that
\begin{align*}
\begin{split}
&\E\left( {
\left\| {u^\varepsilon\left( {t,\xi _1^\varepsilon } \right) - u^\varepsilon\left( {t,\psi _1^\varepsilon } \right)} \right\|^2_{L^2(\calo)}+
\left\| {v^\varepsilon\left( {t,\xi _2^\varepsilon } \right) - v^\varepsilon\left( {t,\psi _2^\varepsilon } \right)} \right\|^2_{L^2(\calo)}} \right)\\
& \le M \E\left( {\left\| {\xi _1^\varepsilon  - \psi _1^\varepsilon }
 \right\|_{L^2(\calo)} ^2+\left\| {\xi _2^\varepsilon  - \psi _2^\varepsilon }
 \right\|_{L^2(\calo)} ^2 } \right)e^{ -\varrho t} ,
 \end{split}
\end{align*}
where  $M$ is a positive  constant independent of $\xi^\varepsilon, \psi^\varepsilon $ and   $\varepsilon$.
\end{lem}

\begin{proof}
For simplicity, we set $(u_1^\varepsilon(t),v_1^\varepsilon(t))=(u^\varepsilon(t,\xi_1), v^\varepsilon(t,\xi_2))$
and $(u_2^\varepsilon(t), v_2^\varepsilon(t))=(u^\varepsilon(t,\psi_1), v^\varepsilon(t,\psi_2))$
 for $t\geq 0$.
By \eqref{aeu3} and \eqref{aeu4}, we get, for all $t>0$,
\begin{align}\label{uc1}
\begin{split}
&d\left( {{u^\varepsilon_1 }\left( t \right) - {u^\varepsilon_2}\left( t \right)} \right) +
 \left( {{A_\varepsilon }{u^\varepsilon_1 }\left( t \right) - {A_0}{u^\varepsilon_2}\left( t \right)} \right)dt\\
 &\quad + \lambda \left( {{u^\varepsilon_1 }\left( t \right) - {u^\varepsilon_2}\left( t \right)} \right)dt +
  \alpha \left( {{u^\varepsilon_1 }\left( t \right) - {u^\varepsilon_2}\left( t \right)} \right)dt\\
 &= \left( {{f_\varepsilon }\left( {y,{u^\varepsilon_1 }\left( t \right)} \right) -
 {f_\varepsilon}\left( {y,{u^\varepsilon_2}\left( t \right)} \right)} \right)dt+ \sum\limits_{k = 1}^\infty
  {\left( \left( {{\varpi _{1,k}}\left( {{u^\varepsilon_1 }\left( t \right)} \right) -
{\varpi_{1,k}}\left( {{u^\varepsilon_2}\left( t \right)} \right)} \right)
  \right)d{W_k}\left( t \right)}
 \end{split}
\end{align}
and
\begin{align}\label{auc1}
\begin{split}
     & d({v}^\varepsilon_1\left( t \right)-v^\varepsilon_2(t))+
     \gamma({v}^\varepsilon_1\left( t \right)-v^\varepsilon_2(t))dt -\beta({u}^\varepsilon_1\left( t \right)-u^\varepsilon_2(t))dt\\
     &=   \sum\limits_{k = 1}^\infty  {\left( ({\varpi _{2,k}}
 \left( {{v}^\varepsilon_1\left( t \right)} \right)-{\varpi _{2,k}}
 \left( {{v}^\varepsilon_2\left( t \right)} \right))
  \right)d{W_k}\left( t \right)}.
 \end{split}
\end{align}
By \eqref{uc1}-\eqref{auc1} and   Ito's formula, we have for $t\geq 0$,
\begin{align}\label{uec2}
\begin{split}
&\E\left(\beta\left\| {{u^\varepsilon_1 }\left( t \right) - {u^\varepsilon_2}\left( t \right)} \right\|_{{H_g}\left( \calo \right)}^2
+\alpha\left\| {{v^\varepsilon_1 }\left( t \right) - {v^\varepsilon_2}\left( t \right)} \right\|_{{H_g}\left( \calo \right)}^2\right)\\
 &= \E\left(\beta\left\| {{\xi ^\varepsilon_1 } - {\psi^\varepsilon_1}} \right\|_{{H_g}\left( \calo \right)}^2
 +\alpha\left\| {{\xi ^\varepsilon_2 } - {\psi^\varepsilon_2}} \right\|_{{H_g}\left( \calo \right)}^2\right)\\
  &\quad- 2\beta\E\left(\int_0^t {{{\left( {{A_\varepsilon }{u^\varepsilon_1 }\left( s \right) -
  {A_\varepsilon}{u^\varepsilon_2}\left( s \right),{u^\varepsilon_1}\left( s \right) -
  {u^\varepsilon_2}\left( s \right)} \right)}_{{H_g}\left( \calo \right)}}ds}\right) \\
 &\quad- 2\beta\lambda\E\left( \int_0^t {{{\| {{u^\varepsilon_1 }\left( s \right) -
 {u^\varepsilon_2}\left( s \right)} \|}^2_{{H_g}\left( \calo\right)}}ds}\right)- 2\alpha\gamma\E\left( \int_0^t {{{\| {{v^\varepsilon_1 }\left( s \right) -
 {v^\varepsilon_2}\left( s \right)} \|}^2_{{H_g}\left( \calo\right)}}ds}\right)\\
 &\quad+ 2\beta\E\left(\int_0^t {{{\left( {{f_\varepsilon }\left( {\cdot,{u^\varepsilon_1 }\left( s \right)} \right)
 - {f_\varepsilon}\left( {\cdot,{u^\varepsilon_2 }\left( s \right)} \right),{u^\varepsilon_1 }\left( s \right)
 - {u^\varepsilon_2}\left( s \right)} \right)}_{{H_g}\left( \calo \right)}}} ds\right)\\
&\quad +\beta \E\left(\sum\limits_{k = 1}^\infty  {\int_0^t {\left\|
 { {
 {\varpi _{1,k}}\left( {{u^\varepsilon_1 }\left( s \right)} \right) -
{\varpi _{1,k}}\left( {{u^\varepsilon_2}\left( s \right)} \right)} } \right\|_{{H_g}\left( \calo \right)}^2ds} }\right) \\
&\quad +\alpha \E\left(\sum\limits_{k = 1}^\infty  {\int_0^t {\left\|
 { {{\varpi _{2,k}}\left( {{v^\varepsilon_1 }\left( s \right)} \right) -
{\varpi _{2,k}}\left( {{v^\varepsilon_2}\left( s \right)} \right)} } \right\|_{{H_g}\left( \calo \right)}^2ds} }\right).\\
 \end{split}
\end{align}

By   (\ref{c3.3})  we obtain
\begin{align}\label{uec3}
\begin{split}
& 2\beta\E\left(\int_0^t {{{\left( {{f_\varepsilon }\left( {\cdot,{u^\varepsilon_1 }\left( s \right)} \right)
 - {f_\varepsilon}\left( {\cdot,{u^\varepsilon_2 }\left( s \right)} \right),{u^\varepsilon_1 }\left( s \right)
 - {u^\varepsilon_2}\left( s \right)} \right)}_{{H_g}\left( \calo \right)}}} ds\right)\\
 &\leq2\varrho_1\E\left(\int_0^t \beta \left\| {{ u^\varepsilon_1 }\left( s \right)
 - {u^\varepsilon_2}\left( s \right)} \right\|_{{H_g}\left( \calo \right)}^2ds\right).
 \end{split}
\end{align}
It follows from \eqref{cv3} we  get
\begin{align}\label{uec4}
\begin{split}
&\beta\E\left(\sum \limits_{k = 1}^\infty  {\int_0^t {\left\| {{\varpi _{1,k}}
\left( {{u^\varepsilon_1 }\left( s \right)} \right) - {\varpi _{1,k}}
\left( {{u^\varepsilon_2}\left( s \right)} \right)} \right\|_{{H_g}\left( \calo \right)}^2dt} }\right)\\
&\quad+\alpha\E\left(\sum\limits_{k = 1}^\infty  {\int_0^t {\left\| {{\varpi _{2,k}}
\left( {{v^\varepsilon_1 }\left( s \right)} \right) - {\varpi _{2,k}}
\left( {{v^\varepsilon_2}\left( s \right)} \right)} \right\|_{{H_g}\left( \calo \right)}^2dt} }\right)\\
& \le  \sum\limits_{k = 1}^\infty  ( L_{1,k}^2+ L_{2,k}^2)
\E\left( \int_0^t {\left(\beta\left\| {{u^\varepsilon_1 }\left( s \right) - {u^\varepsilon_2}\left( s \right)} \right\|_{{H_g}\left( \calo \right)}^2
 +\alpha\left\| {{v^\varepsilon_1 }\left( s \right) - {v^\varepsilon_2}\left( s \right)} \right\|_{{H_g}\left( \calo \right)}^2\right)dt}\right).
 \end{split}
\end{align}

By \eqref{uec2}-\eqref{uec4} we have
\begin{align}\label{uec5}
\begin{split}
&\E\left(\beta\left\| {{u^\varepsilon_1 }\left( t \right) - {u^\varepsilon_2}\left( t \right)} \right\|_{{H_g}\left( \calo \right)}^2
+\alpha\left\| {{v^\varepsilon_1 }\left( t \right) - {v^\varepsilon_2}\left( t \right)} \right\|_{{H_g}\left( \calo \right)}^2\right)\\
 &\leq \E\left(\beta\left\| {{\xi ^\varepsilon_1 } - {\psi^\varepsilon_1}} \right\|_{{H_g}\left( \calo \right)}^2
 +\alpha\left\| {{\xi ^\varepsilon_2 } - {\psi ^\varepsilon_2}} \right\|_{{H_g}\left( \calo \right)}^2\right)\\
 &\quad- (2\lambda-2\varrho_1-\sum\limits_{k = 1}^\infty  ( L_{1,k}^2+ L_{2,k}^2))
 \int_0^t {{\E\left({\beta\| {{u^\varepsilon_1 }\left( s \right) -
 {u^\varepsilon_2}\left( s \right)} \|}^2_{{H_g}\left( \calo\right)}+{{\alpha\| {{v^\varepsilon_1 }\left( s \right) -
 {v^\varepsilon_2}\left( s \right)} \|}^2_{{H_g}\left( \calo\right)}}\right)}ds}.
 \end{split}
\end{align}
By  Gronwall's inequality, we completes the proof.

\end{proof}

\begin{thm}\label{Tuim}
Suppose \eqref{cs1}-\eqref{La} and \eqref{uc0} hold.
Then \eqref{aeu3} has a unique invariant
measure $\mu^\varepsilon$ on $L^2(\calo)\times L^2(\calo)$.
\end{thm}

\begin{proof}
Let $\mu$ and $\mu^{*}$ be invariant measures of
\eqref{aeu3} for a fixed $\varepsilon \in (0, \varepsilon_0)$, and   $\phi: L^2(\calo)\times L^2(\calo)\rightarrow \R$
be a bounded uniformly continuous function.
Then by the definition of invariant measures and Fubini's theorem, we have
\begin{align}\label{uim1}
\begin{split}
& \left| {\left( {\phi, \mu } \right) - \left( {\phi, \mu ^* } \right)} \right| =
\left| {\left( {\phi ,p_{t}^{\varepsilon,*} \mu } \right) - \left( {\phi, p_{t}^{\varepsilon,*} \mu ^* } \right)} \right| =
\left| {\left( {p_{t}^\varepsilon \phi, \mu } \right) - \left( {p_{t}^\varepsilon \phi, \mu ^* } \right)} \right| \\
 & = \left| {\int_{L^2 \left( \calo \right) \times L^2 \left( \calo \right)} {\E\left( {\phi
  \left( {w^\varepsilon  \left( {t,\xi } \right)} \right)} \right)\mu \left( {d\xi } \right) -
   \int_{L^2 \left( \calo \right) \times L^2 \left( \calo \right)}
   {\E\left( {\phi \left( {w^\varepsilon  \left( {t,\xi ^* } \right)} \right)} \right)\mu ^* \left( {d\xi^* } \right)} } } \right| \\
 & \le \int_{L^2 \left( \calo \right) \times L^2 \left( \calo \right)}
  {\int_{L^2 \left( \calo \right) \times L^2 \left( \calo \right)} {\left|
   {\E\left( {\phi \left( {w^\varepsilon  \left( {t,\xi } \right)} \right) - \phi \left( {w^\varepsilon
  \left( {t,\xi ^* } \right)} \right)} \right)} \right|} \mu \left( {d\xi } \right)\mu ^* \left( {d\xi^* } \right)},
 \end{split}
\end{align}
where $p_{t}^{\varepsilon,*}$ is the dual operator of $p_{t}^{\varepsilon}$.
From Lemma \ref{Lscu} and the Lebesgue dominated convergence theorem, it follows that
\begin{align}\label{uim2}
\int_{L^2 \left( \calo \right) \times L^2 \left( \calo \right)} {\int_{L^2 \left( \calo \right)
 \times L^2 \left( \calo \right)} {\left| {\E\left( {\phi \left( {w^\varepsilon  \left( {t,\xi } \right)} \right)
  - \phi \left( {w^\varepsilon  \left( {t,\xi ^* } \right)} \right)}
 \right)} \right|} \mu \left( {d\xi } \right)\mu ^* \left( {d\xi^* } \right)}  \to 0,\quad \text{as}\quad t \to \infty.
\end{align}
By \eqref{uim1} and \eqref{uim2}, we obtain
\[
\left( {\phi, \mu } \right) = \left( {\phi, \mu ^* } \right),
\]
from which we can obtain $\mu=\mu^{*}$. Therefore, by Theorem \ref{Tie1} we find that \eqref{aeu3} has a unique
invariant measure $\mu$ for every $\varepsilon\in (0,\varepsilon_0)$.
This completes the proof.

\end{proof}

Repeating the procedure of Theorem \ref{Tuim}, we also get the following result.
\begin{thm}\label{Tuima}
Suppose \eqref{cs1}-\eqref{La} and \eqref{uc0} hold.
Then \eqref{aeu4} has a unique invariant
measure $\mu^0$ on $L^2(\mathcal Q)\times L^2(\mathcal Q)$.
\end{thm}

\section{Limits    of  Invariant Measures  as  $\varepsilon
\to 0$  }
\setcounter{equation}{0}

In this section, we discuss
the limiting behavior of invariant measures
of problem \eqref{aeu3}
as   $\varepsilon\to 0$.
We first prove an abstract theorem  to guarantee that
any limiting point of
 invariant measures is still
  invariant,
and then apply the abstract result to the stochastic system
\eqref{aeu3}.

For simplicity, in this section,
we write  $Z_1= L^2(\mathcal O)\times L^2(\mathcal O)$, $Z_0= L^2(\mathcal Q)\times L^2(\mathcal Q)$, and
 $d_i(\varphi_1,\varphi_2)=\|\varphi_1-\varphi_2\|_{Z_i}$,
  for $\varphi_1,\varphi_2\in Z_i$ with $i=0,1$.
For every  $\varphi=(\varphi_1,\varphi_2)\in Z_1$, define an operator $\mathcal M:Z_1\rightarrow Z_0$ by,
 $$
 \mathcal M \varphi
 (y^*)
 =(\int_0^1 {\varphi_1 (y^*, y_{n+1}) d{y_{n + 1}}},\int_0^1 {\varphi_2 (y^*, y_{n+1}) d{y_{n + 1}}}) ,
 \quad  \forall  \ y^* \in  {\mathcal Q}.
 $$
 Given  $M>0$ and
$\varepsilon\in (0, \varepsilon_0)$
with $\varepsilon_0>0$,
denote  by
\be\label{comkem}
K_\varepsilon (M) = \left\{  (u, v) \in
 H ^1 ( \mathcal O  )\times  H ^1 ( \mathcal O  )
:   \left\| (u,v) \right\| _{ H_\varepsilon ^1
 ( \mathcal O  )\times  H ^1_\varepsilon ( \mathcal O  )  }  \le M  \right \}  .
\ee
Then we  find  that for every fixed $M>0$,
 $K_{\varepsilon_1}  (M) \subseteq
K_{\varepsilon_2}  (M)$
for any $\varepsilon_1 \le \varepsilon_2$.

Suppose for every $\varepsilon\in (0,
\varepsilon_0) $,
     $\{ X^\varepsilon (t, 0, \varphi^\varepsilon), t\geq 0\}$
   is  a stochastic process in the state space
   $Z_1$  with initial value $\varphi^\varepsilon
   \in Z_1$ at initial time $0$.
   Similarly, we assume
     $\{ X^0 (t, 0, \varphi^0), t\geq 0\}$
   is  a stochastic process in
   $Z_0$  with initial value $\varphi^0
   \in Z_0$ at initial time $0$.
      We also assume   the
     probability transition operators
     of  $X^\varepsilon$ and $X^0$
are Feller.
Recall that  $UC_b(Z_i)$, $i=0,1$,
is the Banach  space   of
 all bounded uniformly continuous functions defined on $Z_i$
 with uniform norm.

Throughout this section, we assume that
for every $t\ge 0$,   $M>  0$ and $\eta>0$,
\begin{equation}\label{h}
\mathop {\lim }\limits_{\varepsilon  \to 0} \mathop {\sup }
\limits_{\varphi^\varepsilon  \in K_\varepsilon(M)}
P\left(
{d_0 \left( {\mathcal M X^\varepsilon \left( {t, 0,  \varphi^\varepsilon} \right) , \
X^0 \left( {t, 0, \mathcal M \varphi^\varepsilon } \right)} \right) \ge \eta }
\right ) = 0.
\end{equation}

\begin{thm}\label{Tmpc}
Let  \eqref{h}  hold and
 $ \{\varepsilon_n\}_{n=1}^\infty$  be a decreasing sequence
 in   $ (0, \varepsilon_0)$.
 Suppose
$\mu^{\varepsilon_n}$
is   an invariant measure
of  $X^{\varepsilon_n}$  on  $Z_1$
for  all $n\in \N$, and  $\{\mu^{\varepsilon_n}  \}_{n=1}^\infty$
is tight in the sense that
for every $\delta>0$, there exists
  $M_1=M_1(\delta)>0 $ such that
\be\label{Tmpc 1}
 \mu^{\varepsilon_n} ( K_{\varepsilon_n}(M_1))
 > 1- \delta \quad \text{for all } \ n\in \N.
\ee
 Then  we have:

 (i)  The sequence $\{
 \mu^{\varepsilon_n}\circ {\mathcal M}^{-1}\}_{n=1}^\infty$
 is tight on  $Z_0$.

 (ii) If  $ \varepsilon_n \to 0$ and $\mu$ is a probability measure
 on  $Z_0$ such that $\mu^{\varepsilon_n}\circ {\mathcal M}^{-1} \rightarrow \mu$ weakly,
then  $\mu$
must be an invariant measure of $X^0$.
\end{thm}

\begin{proof}
 $(i)$.  Given  $\delta>0$, let    $M_1=M_1(\delta)>0$
 be the constant as given by  \eqref{Tmpc 1}.
 Denote by $K_0 =
  \{ \mathcal M\varphi : \varphi \in K_{\varepsilon_1} (M_1)\}$.
 Then $K_0$ is a compact subset of $Z_0$   and
 for all $n\in \N$,
\be\label{wan0}
\mu^{\varepsilon_n}\circ {\mathcal M}^{-1}(  K_0)
\geq\mu^{\varepsilon_n}( K_{\varepsilon_1} (M_1))
\geq\mu^{\varepsilon_n}( K_{\varepsilon_n} (M_1))
>1-\delta,
\ee
 which shows that
    $\{\mu^{\varepsilon_n}\circ {\mathcal M}^{-1}\}$  is tight
    on $Z_0$.

 $(ii)$.  We only need to verify that for all   $\vartheta\in UC_b(Z_0)$ and $t>0$,
\be\label{wan1}
\int_{Z_0} {\E
\left ( \vartheta\left( {X^0 \left( {t,0,x} \right)} \right)
\right )}
 \mu \left( {dx} \right) = \int_{Z_0} {\vartheta\left( x \right)\mu \left( {dx} \right)}.
\ee
By the invariance of $\mu^{\varepsilon_n}$ we have
\begin{align*}\int_{Z_0} \vartheta( x)\mu ^{\varepsilon_n} \circ {\mathcal M}^{-1}(dx)&=\int_{Z_1}
 \vartheta\left( {\mathcal M}\xi \right)\mu ^{\varepsilon _n } (d\xi)\nonumber\\
&= \int_{Z_1} {\E
\left (
 \vartheta\left( {{\mathcal M}
  X^{\varepsilon _n }  \left( {t,0, \xi} \right)}
   \right) \right ) \mu ^{\varepsilon _n } \left( {d\xi} \right)}
\end{align*}
 which together with \eqref{wan0} yields that
\begin{align}\label{wan3}
\begin{split}
& \left| {\int_{Z_0} {\E \left (
 \vartheta\left( {X^0 \left( {t,0,x} \right)} \right) \right )}
 \mu^{\varepsilon_n}\circ {\mathcal M}^{-1} \left( {dx} \right) -
 \int_{Z_0} {\vartheta\left( x \right)\mu ^{\varepsilon_n} \circ {\mathcal M}^{-1}
  \left( {dx} \right)} } \right| \\
 & \le \int_{Z_1} {\E
 \left (
 \left| {\vartheta\left( {X^0 \left( {t,0,{\mathcal M}
 \xi } \right)} \right)
 - \vartheta\left( {\mathcal M}{X^{\varepsilon _n }
  \left( {t,0,\xi} \right)} \right)  } \right| \right )}
 \mu ^{\varepsilon _n } \left( {d\xi } \right) \\
 & \le \int_{ K_{\varepsilon_n}(M_1) }
  \E \left (
  \left|
 \vartheta ( {X^0 \left( {t,0,{\mathcal M}\xi} \right ) } )
 - \vartheta ({\mathcal M} {X^{\varepsilon _n } \left( {t,0,\xi} \right)  }  )
  \right| \right )
  \mu ^{\varepsilon _n } \left( {d\xi} \right) \\
 &+ \int_{Z_1\setminus K_{\varepsilon_n}(M_1)}
  \E \left (
  \left|
 \vartheta ( {X^0 \left( {t,0,
 \calm\xi} \right ) } )
 - \vartheta
 ( {\mathcal M}{X^{\varepsilon _n } \left( {t,0,\xi} \right)  }  )   \right|
 \right )
  \mu ^{\varepsilon _n } \left( {d\xi} \right)\\
   & \le \int_{ K_{\varepsilon_n}(M_1)}
  \E \left (
  \left|
\vartheta ( {X^0 \left( {t,0,{\mathcal M}\xi} \right ) } )
 - \vartheta( {\mathcal M}{X^{\varepsilon _n } \left( {t,0,\xi} \right)  }  )
  \right| \right )
  \mu ^{\varepsilon_n } \left( {d\xi} \right) +2\delta
  \sup_{x\in Z_0} |\vartheta(x)|.
  \end{split}
\end{align}
 Since $\vartheta\in UC_b(Z_0)$,  given $\delta>0$, there exists
  $\eta>0$ such that
  $|\vartheta(y)-\vartheta(z)|<\delta$ if   $d_0(y,z)<\eta$.
Then we get
\begin{align}\label{wan4}
\begin{split}
 &   \int_{ K_{\varepsilon_n}(M_1) }
  \E \left (
  \left|
 \vartheta ( {X^0 \left( {t,0,{\mathcal M}\xi} \right ) } )
 - \vartheta
 ( {\mathcal M}{X^{\varepsilon _n } \left( {t,0,\xi} \right)  }  )
  \right| \right )
  \mu ^{\varepsilon _n } \left( {d\xi} \right) \\
  &=  \int_{ K_{\varepsilon_n}(M_1) }
  \left (
  \int_{\left\{
  d_0 \left(
{\mathcal M X^{\varepsilon_n } \left( {t,0,\xi} \right)  } , \
{X^0 \left( {t,0,\mathcal M\xi} \right ) }
  \right  )
  \ge \eta  \right \} }
  \left|
  \vartheta ( {X^0 \left( {t,0,\mathcal M\xi} \right ) } )
 - \vartheta
 ( \mathcal M{X^{\varepsilon _n } \left( {t,0,\xi} \right)  }  )
   \right |   P(d\omega)
  \right )
    \mu ^{\varepsilon_n } \left( {d\xi} \right) \\
   &\quad+
     \int_{ K_{\varepsilon_n}(M_1)}
  \left (
  \int_{\left\{
  d_0 \left(
{\mathcal MX^{\varepsilon_n } \left( {t,0,\xi} \right)  }, \
{X^0 \left( {t,0,\mathcal M\xi} \right ) }
  \right  )
  < \eta \right \} }
  \left|
  \vartheta ( {X^0 \left( {t,0,\mathcal M\xi} \right ) } )
 - \vartheta
 ( \mathcal M{X^{\varepsilon _n } \left( {t,0,\xi} \right)  }  )
   \right |   P(d\omega)
  \right )
    \mu ^{\varepsilon_n } \left( {d\xi} \right) \\
  &\le 2\sup_{x\in Z_0} |\vartheta(x)|
    \mathop {\sup }\limits_{\xi \in   K_{\varepsilon_n}(M_1) }
     P\left(
  {\left\{
  d_0 \left(
{\mathcal M X^{\varepsilon _n } \left( {t,0,\xi} \right)  }, \
{X^0 \left( {t,0,\mathcal M\xi} \right ) }
  \right  )
  \ge \eta  \right \} }
  \right )
  + \delta.
  \end{split}
 \end{align}
 It follows from \eqref{h}  and  \eqref{wan3}-\eqref{wan4} that
\be \label{wan5}
\lim_{n\to \infty}
 \left| {\int_{Z_0} {\E
 \left (
  \vartheta\left( {X^0 \left( {t,0,x} \right)} \right)\right )}
 \mu^{\varepsilon_n}\circ {\mathcal M}^{-1} \left( {dx} \right) -
 \int_{Z_0} {\vartheta\left( x \right)\mu ^{\varepsilon_n} \circ {\mathcal M}^{-1}
  \left( {dx} \right)} } \right|
  \le  \delta  + 2\delta  \sup_{x\in Z_0} |\vartheta(x)|.
  \ee
  Letting $ \delta \to 0$,
  since   $\mu^{\varepsilon_n}\circ {\mathcal M}^{-1}
   \rightarrow \mu$ weakly, by \eqref{wan5}
   we
 get  \eqref{wan1}, as desired.
\end{proof}

The following result on   average of  functions
 can be proved similarly as the lemma 3.1     in \cite{hale1992reaction}.

\begin{lem} \label{aaL5.3}
If $w\in H^1(\mathcal O)\times H^1(\mathcal O)$, then $\mathcal Mw\in H^1(\mathcal Q)\times H^1(\mathcal Q)$ and
\[
\left\| {w - \mathcal Mw} \right\|_{H_g \left(\mathcal O \right)\times H_g \left(\mathcal O \right)}
 \le c\varepsilon \left\| w \right\|_{H_\varepsilon ^1 \left(\mathcal O \right)\times H_\varepsilon ^1 \left(\mathcal O \right)},
\]
where $c$ is a constant   independent of $\varepsilon$.
\end{lem}

In the sequel, we further assume the functions $G_i$,  $F$ and $\sigma_{i,k}$, for $i=1,2$ and $k\in \N$, satisfy
 \begin{equation}\label{cg}
\left\| {G_{i,\varepsilon}
  - G_{i,0} } \right\|_{L^2 \left( \mathcal O  \right)}
  \le \kappa_1\varepsilon  ,
\end{equation}
\begin{equation}\label{cF}
 \left\| {F_\varepsilon(\cdot,s)   - F_0(\cdot,s) } \right\|_{L^2 \left( \mathcal O  \right)}
  \le \kappa_2\varepsilon ,\quad \text{for all}\,\, s\in {\mathbb{R}},
\end{equation}
and
 \begin{equation}\label{cs}
\left\| {\sigma_{i,k,\varepsilon}
  - \sigma_{i,k,0} } \right\|_{L^2 \left( \mathcal O  \right)}
  \le \varsigma_k\varepsilon,
\end{equation}
where $\kappa_1,\kappa_2$ and $\varsigma_k$, $k\in \N$, are positive constants and $
\sum\limits_{k = 1}^\infty  {\varsigma _k^2 }  < \infty.
$
 By \eqref{Ftof} and \eqref{cF} we have
\begin{equation}\label{cf}
\left\| {f_\varepsilon(\cdot,s)   - f_0(\cdot,s) } \right\|_{L^2 \left( \mathcal O  \right)}
  \le \kappa_2\varepsilon ,\quad \text{for all}\,\, s\in {\mathbb{R}}.
\end{equation}

The next lemma is concerned with the convergence of
the solutions of \eqref{aeu3} as $\varepsilon \to 0$.

\begin{thm}\label{Tee}
Suppose \eqref{cs1}-\eqref{La} and \eqref{cg}-\eqref{cs} hold.
Then   for every $L>0$,  $\eta>0$ and $t\geq 0$,
\[\mathop {\lim }\limits_{\varepsilon  \to 0} \mathop {\sup }\limits_{{{\left\| {{\xi ^\varepsilon }}
 \right\|}_{ H_\varepsilon ^1\left( \calo\right)\times H_\varepsilon ^1\left( \calo\right)}} \le L}P\left( {\left\| {\calm{w^\varepsilon }
 \left( {t,{\xi ^\varepsilon}} \right) - {w^0}\left( {t,\calm{\xi ^\varepsilon }}
  \right)} \right\|_{ L^2(\mathcal Q)\times L^2(\mathcal Q)}}\geq \eta\right) = 0.\]
\end{thm}

\begin{proof}
By \eqref{aeu3} and \eqref{aeu4}, we get, for all $t>0$,
\begin{align}\label{uec1}
\begin{split}
&d\left( {{u^\varepsilon }\left( t \right) - {u^0}\left( t \right)} \right) +
 \left( {{A_\varepsilon }{u^\varepsilon }\left( t \right) - {A_0}{u^0}\left( t \right)} \right)dt\\
 &\quad + \lambda \left( {{u^\varepsilon }\left( t \right) - {u^0}\left( t \right)} \right)dt +
  \alpha \left( {{u^\varepsilon }\left( t \right) - {u^0}\left( t \right)} \right)dt\\
 &= \left( {{f_\varepsilon }\left( {y,{u^\varepsilon }\left( t \right)} \right) -
 {f_0}\left( {y^*,{u^0 }\left( t \right)} \right)} \right)dt
 +\left( G_{1,\varepsilon}  (y)
 -  G_{1,0}  (  y^{\ast} ) \right ) dt
 \\
 &\quad+ \sum\limits_{k = 1}^\infty  {\left( {\left( {{\sigma _{1,k,\varepsilon }}\left( y \right) -
 {\sigma _{1,k,0}}\left( y^* \right)} \right) + \left( {{\varpi _{1,k}}\left( {{u^\varepsilon }\left( t \right)} \right) -
{\varpi_{1,k}}\left( {{u^0}\left( t \right)} \right)} \right)}
  \right)d{W_k}\left( t \right)}
 \end{split}
\end{align}
and
\begin{align}\label{auec1}
\begin{split}
     & d({v}^\varepsilon\left( t \right)-v^0(t))+
     \gamma({v}^\varepsilon\left( t \right)-v^0(t))dt -\beta({u}^\varepsilon\left( t \right)-u^0(t))dt= (G_{2,\varepsilon}(y)-G_{2,0}(y))dt \\
&\quad+ \sum\limits_{k = 1}^\infty  {\left( {({{\sigma} _{2,k,\varepsilon}}\left( y \right)-{{\sigma} _{2,k,0}}\left( y \right))
 + ({\varpi _{2,k}}
 \left( {{v}^\varepsilon\left( t \right)} \right)-{\varpi _{2,k}}
 \left( {{v}^0\left( t \right)} \right))}
  \right)d{W_k}\left( t \right)}.
 \end{split}
\end{align}

By \eqref{uec1}-\eqref{auec1} and   Ito's formula,
we get  for $t\geq 0$,
\begin{align}\label{uc2}
\begin{split}
&\beta\left\| {{u^\varepsilon }\left( t \right) - {u^0}\left( t \right)} \right\|_{{H_g}\left( \calo \right)}^2
+\alpha\left\| {{v^\varepsilon }\left( t \right) - {v^0}\left( t \right)} \right\|_{{H_g}\left( \calo \right)}^2\\
 &= \beta\left\| {{\xi ^\varepsilon_1 } - {\xi ^0_1}} \right\|_{{H_g}\left( \calo \right)}^2
 +\alpha\left\| {{\xi ^\varepsilon_2 } - {\xi ^0_2}} \right\|_{{H_g}\left( \calo \right)}^2\\
  &\quad- 2\beta\int_0^t {{{\left( {{A_\varepsilon }{u^\varepsilon }\left( s \right) -
  {A_0}{u^0}\left( s \right),{u^\varepsilon }\left( s \right) - {u^0}\left( s \right)} \right)}_{{H_g}\left( \calo \right)}}ds} \\
 &\quad- 2\beta\lambda \int_0^t {{{\| {{u^\varepsilon }\left( s \right) -
 {u^0}\left( s \right)} \|}^2_{{H_g}\left( \calo\right)}}ds}- 2\alpha\gamma \int_0^t {{{\| {{v^\varepsilon }\left( s \right) -
 {v^0}\left( s \right)} \|}^2_{{H_g}\left( \calo\right)}}ds}\\
  &\quad + 2\beta\int_0^t {{{\left( {{G_{1,\varepsilon} }
 - {G_{1,0}},{u^\varepsilon }\left( s \right)
 - {u^0}\left( s \right)} \right)}_{{H_g}\left( \calo \right)}}} ds\\
 &\quad+ 2\alpha\int_0^t {{{\left( {{G_{2,\varepsilon} }
 - {G_{2,0}},{v^\varepsilon }\left( s \right)
 - {v^0}\left( s \right)} \right)}_{{H_g}\left( \calo \right)}}} ds \\
 &\quad+ 2\beta\int_0^t {{{\left( {{f_\varepsilon }\left( {\cdot,{u^\varepsilon }\left( s \right)} \right)
 - {f_0}\left( {\cdot,{u^\varepsilon }\left( s \right)} \right),{u^\varepsilon }\left( s \right)
 - {u^0}\left( s \right)} \right)}_{{H_g}\left( \calo \right)}}} ds\\
&\quad +\beta \sum\limits_{k = 1}^\infty  {\int_0^t {\left\|
 {{\sigma _{1,k,\varepsilon }}
- {\sigma _{1,k,0}} + {
 {\varpi _{1,k}}\left( {{u^\varepsilon }\left( s \right)} \right) -
{\varpi _{1,k}}\left( {{u^0}\left( s \right)} \right)} } \right\|_{{H_g}\left( \calo \right)}^2ds} } \\
&\quad +\alpha \sum\limits_{k = 1}^\infty  {\int_0^t {\left\|
 {{\sigma _{2,k,\varepsilon }}
- {\sigma _{2,k,0}} + {
 {\varpi _{2,k}}\left( {{v^\varepsilon }\left( s \right)} \right) -
{\varpi _{2,k}}\left( {{v^0}\left( s \right)} \right)} } \right\|_{{H_g}\left( \calo \right)}^2ds} }\\
 &\quad+ 2\beta\sum\limits_{k = 1}^\infty
 {\int_0^t {{{\left( {{\sigma _{1,k,\varepsilon }}
  - {\sigma _{1,k,0}} ,{u^\varepsilon }\left( s \right) -
  {u^0}\left( s \right)} \right)}_{{H_g}\left(\calo \right)}}d{W_k}\left( s \right)} }\\
  &\quad+ 2\alpha\sum\limits_{k = 1}^\infty
 {\int_0^t {{{\left( {{\sigma _{2,k,\varepsilon }}
  - {\sigma _{2,k,0}} ,{v^\varepsilon }\left( s \right) -
  {v^0}\left( s \right)} \right)}_{{H_g}\left(\calo \right)}}d{W_k}\left( s \right)} }\\
&\quad+ 2\beta\sum\limits_{k = 1}^\infty  {\int_0^t {{{\left( {
{\varpi _{1,k}}\left( {{u^\varepsilon }\left( s \right)} \right) -
{\varpi _{1,k}}\left( {{u^0}\left( s \right)} \right),{u^\varepsilon }\left( s \right)
 - {u^0}\left( s \right)} \right)}_{{H_g}\left( \calo \right)}}d{W_k}\left( s \right)}.}
  \\
&\quad+ 2\alpha\sum\limits_{k = 1}^\infty  {\int_0^t {{{\left( {
{\varpi _{2,k}}\left( {{v^\varepsilon }\left( s \right)} \right) -
{\varpi _{2,k}}\left( {{v^0}\left( s \right)} \right),{v^\varepsilon }\left( s \right)
 - {v^0}\left( s \right)} \right)}_{{H_g}\left( \calo \right)}}d{W_k}\left( s \right)}.}
 \end{split}
\end{align}
For the third term on the right-hand side of \eqref{uc2}, we have
\begin{align}\label{uc3}
\begin{split}
 &- 2\beta\int_0^t {{{\left( {{A_\varepsilon }{u^\varepsilon }
 \left( s \right) -
  {A_0}{u^0}\left( s \right),{u^\varepsilon }\left( s \right) - {u^0}\left( s \right)} \right)}_{{H_g}\left( \calo \right)}}ds} \\
 &=  - 2\beta\int_0^t {{{\left( {{A_\varepsilon }{u^\varepsilon }\left( s \right),{u^\varepsilon }
 \left( s \right) - {u^0}\left( s \right)} \right)}_{{H_g}\left( \calo\right)}}ds}  +
 2\beta\int_0^t {{{\left( {{A_0}{u^0}\left( s \right),{u^\varepsilon }\left( s \right) -
  {u^0}\left( s \right)} \right)}_{{H_g}\left( \calo \right)}}ds} \\
 &=  - 2\beta\int_0^t {{a_\varepsilon }\left( {{u^\varepsilon }\left( s \right),{u^\varepsilon }\left( s \right)
 - {u^0}\left( s \right)} \right)ds}  + 2\beta\sum\limits_{i = 1}^n {\int_0^t {{{\left( {u_{{y_i}}^0\left( s \right),
 {{\left( {{u^\varepsilon }\left( s \right) - {u^0}\left( s \right)} \right)}_{{y_i}}}} \right)}_{{H_g}\left( \calo \right)}}ds} } \\
 &=  - 2\beta\int_0^t {{a_\varepsilon }\left( {{u^\varepsilon }\left( s \right),{u^\varepsilon }\left( s \right)
  - {u^0}\left( s \right)} \right)ds}  + 2\beta\int_0^t {{a_\varepsilon }\left( {{u^0}\left( s \right),{u^\varepsilon }\left( s \right)
   - {u^0}\left( s \right)} \right)ds} \\
 &\quad+ 2\beta\sum\limits_{i = 1}^n {\int_0^t {{{\left( {\frac{{{g_{{y_i}}}}}{g}u_{{y_i}}^0\left( s \right),{y_{n + 1}}
 \left( {u_{{y_{n + 1}}}^\varepsilon \left( s \right) - u_{{y_{n + 1}}}^0\left( s \right)}
 \right)} \right)}_{{H_g}\left( \calo \right)}}ds} } \\
 &=  - 2\beta\int_0^t {{a_\varepsilon }\left( {{u^\varepsilon }\left( s \right) -
 {u^0}\left( s \right),{u^\varepsilon }\left( s \right) - {u^0}\left( s \right)} \right)ds} \\
 &\quad+ 2\beta\sum\limits_{i = 1}^n {\int_0^t {{{\left( {\frac{{{g_{{y_i}}}}}{g}u_{{y_i}}^0
 \left( s \right),{y_{n + 1}}\left( {u_{{y_{n + 1}}}^\varepsilon \left( s \right) -
  u_{{y_{n + 1}}}^0\left( s \right)} \right)} \right)}_{{H_g}\left( \calo \right)}}ds.} }
 \end{split}
\end{align}
By   (\ref{c3.3}) and (\ref{cf}) we obtain
\begin{align}\label{uc4}
\begin{split}
&2\beta\int_0^t{\left( {{f_\varepsilon }\left( {\cdot,{u^\varepsilon }\left( s \right)} \right) -
{f_0}\left( {{\cdot},{u^\varepsilon }\left( s \right)} \right),{u^\varepsilon }\left( s \right)
 - {u^0}\left( s \right)} \right)_{{H_g}\left( \calo \right)}}ds\\
 &= 2\beta\int_0^t{\left( {f\left( {{y^{*} },\varepsilon g\left( {{y^{*} }} \right){y_{n + 1}},
 {u^\varepsilon }\left( s \right)} \right) - f\left( {{y^{*} },0,{u^0}\left( s \right)} \right),
 {u^\varepsilon }\left( s \right) - {u^0}\left( s \right)} \right)_{{H_g}\left( \calo \right)}}ds\\
& = 2\beta\int_0^t{\left( {f\left( {{y^{*} },\varepsilon g\left( {{y^{*} }} \right){y_{n + 1}},
{u^\varepsilon }\left( s \right)} \right) - f\left( {{y^{*} },\varepsilon g\left( {{y^{*} }}
 \right){y_{n + 1}},{u^0}\left( s \right)} \right),{u^\varepsilon }\left( s \right) -
 {u^0}\left( s \right)} \right)_{{H_g}\left( \calo\right)}}ds\\
 &\quad+ 2\beta\int_0^t{\left( {f\left( {{y^{*} },\varepsilon g\left( {{y^{*} }} \right){y_{n + 1}},
 {u^0}\left( s \right)} \right) - f\left( {{y^{*} },0,{u^0}\left( s \right)} \right),{u^\varepsilon }
 \left( s \right) - {u^0}\left( s \right)} \right)_{{H_g}\left( \calo \right)}}ds\\
 &\le 2\beta\varrho_1\int_0^t \left\| {{u^\varepsilon }\left( s \right) - {u^0}\left( s \right)} \right\|_{{H_g}\left( \calo \right)}^2ds\\
 &\quad + 2\beta\int_0^t{\left\| {f\left( {{y^{*} },\varepsilon g\left( {{y^{*} }} \right){y_{n + 1}},
 {u^0}\left( s \right)} \right) - f\left( {{y^{*} },0,{u^0}\left( s \right)} \right)} \right\|_{{H_g}
 \left( \calo \right)}}{\left\| {{u^\varepsilon }\left( s \right) - {u^0}\left( s \right)} \right\|_{{H_g}\left( \calo \right)}}ds\\
 &\le 2\beta\varrho_1 \int_0^t\left\| {{u^\varepsilon }\left( s \right) - {u^0}\left( s \right)}
 \right\|_{{H_g}\left( \calo \right)}^2ds + c_1{\kappa _2}\varepsilon \int_0^t{\left\| {{u^\varepsilon }
 \left( s \right) - {u^0}\left( s \right)} \right\|_{{H_g}\left( \calo \right)}}ds\\
 &\le 2\beta\varrho_1 \int_0^t\left\| {{u^\varepsilon }\left( s \right) - {u^0}\left( s \right)} \right\|_{{H_g}
 \left( \calo \right)}^2ds + c_1{\kappa _2}\varepsilon\int_0^t \left( {1 + 2\left\| {{u^\varepsilon }
 \left( s \right)} \right\|_{{H_g}\left( \calo \right)}^2 + 2\left\| {{u^0}\left( s \right)}
  \right\|_{{H_g}\left( \calo \right)}^2} \right)ds.
 \end{split}
\end{align}
By  (\ref{cg}), we  get
\begin{align}\label{uc5}
\begin{split}
 &2\beta\int_0^t {\left( {G_{1,\varepsilon}   - G_{1,0} , u^\varepsilon
   \left( s \right) - u^0 \left( s \right)} \right)_{H_g
    \left( \calo \right)} } ds+2\alpha\int_0^t {\left( {G_{2,\varepsilon}   - G_{2,0} , v^\varepsilon
   \left( s \right) - v^0 \left( s \right)} \right)_{H_g
    \left( \calo \right)} } ds \\
  &\le 2\beta\int_0^t {\left\| {G_{1,\varepsilon}
   - G_{1,0}  }
  \right\|_{H_g \left(  \calo \right)} \left\| {u^\varepsilon  \left( s \right) - u^0 \left( s \right)}
   \right\|_{H_g \left( \calo  \right)} } ds\\
  &\quad +2\alpha \int_0^t {\left\| {G_{2,\varepsilon}
   - G_{2,0}  }
  \right\|_{H_g \left(  \calo \right)} \left\| {v^\varepsilon  \left( s \right) - v^0 \left( s \right)}
   \right\|_{H_g \left( \calo  \right)} } ds \\
  &\le c_2\kappa _1 \varepsilon \int_0^t {\left(\left\| {u^\varepsilon  \left( s \right) - u^0 \left( s \right)}
   \right\|_{H_g \left( \calo  \right)}+\left\| {v^\varepsilon  \left( s \right) - v^0 \left( s \right)}
   \right\|_{H_g \left( \calo  \right)} \right)} ds \\
  &\le c_2\kappa _1 \varepsilon \int_0^t {\left( {2 + 2\left\| {u^\varepsilon  \left( s \right)}
  \right\|_{H_g \left(  \calo  \right)}^2  + 2\left\| {u^0 \left( s \right)} \right\|_{H_g \left( \calo  \right)}^2
  + 2\left\| {v^\varepsilon  \left( s \right)}
  \right\|_{H_g \left(  \mathcal Q \right)}^2  +
  2\left\| {v^0 \left( s \right)} \right\|_{H_g \left( \mathcal Q  \right)}^2 } \right)} ds.
 \end{split}
\end{align}
By  \eqref{cs}, we  get
\begin{align}\label{uc6}
\begin{split}
2\beta\sum\limits_{k = 1}^\infty  {\int_0^t {\left\|
 {{\sigma _{1,k,\varepsilon }}  -
{\sigma _{1,k,0}} } \right\|_{{H_g}\left( \calo \right)}^2dt} }
+2\alpha\sum\limits_{k = 1}^\infty  {\int_0^t {\left\|
 {{\sigma _{2,k,\varepsilon }}  -
{\sigma _{2,k,0}} } \right\|_{{H_g}\left( \calo \right)}^2dt} }
 \le {c _3}{\varepsilon ^2}t.
 \end{split}
\end{align}
It follows from \eqref{cv3} we  get
\begin{align}\label{uc7}
\begin{split}
&2\beta\sum\limits_{k = 1}^\infty  {\int_0^t {\left\| {{\varpi _{1,k}}
\left( {{u^\varepsilon }\left( s \right)} \right) - {\varpi _{1,k}}
\left( {{u^0}\left( s \right)} \right)} \right\|_{{H_g}\left( \calo \right)}^2dt} }\\
&\quad+2\alpha\sum\limits_{k = 1}^\infty  {\int_0^t {\left\| {{\varpi _{2,k}}
\left( {{v^\varepsilon }\left( s \right)} \right) - {\varpi _{2,k}}
\left( {{v^0}\left( s \right)} \right)} \right\|_{{H_g}\left( \calo \right)}^2dt} }\\
& \le  \sum\limits_{k = 1}^\infty  (2\beta L_{1,k}^2+2\alpha L_{2,k}^2)
 \int_0^t {\left(\left\| {{u^\varepsilon }\left( s \right) - {u^0}\left( s \right)} \right\|_{{H_g}\left( \calo \right)}^2
 +\left\| {{v^\varepsilon }\left( s \right) - {v^0}\left( s \right)} \right\|_{{H_g}\left( \calo \right)}^2\right)dt}.
 \end{split}
\end{align}
Finally, by (\ref{a4.2}), we have
\begin{align}\label{uc6}
\begin{split}
&2\beta \sum\limits_{i=1}^{n} { \int_{0}^t\left( {\frac{{g_{y_i} }}{g} u^0 _{y_i }(s),y_{n+1}
  ( u^\varepsilon_{y_{n+1}}(s) -u^0_{y_{n+1}}(s)  )
    } \right)_{H_g({\mathcal O}) }ds}\\
   &=2\beta\sum\limits_{i=1}^{n}{ \int_{0}^t\left( {g_{y_i}  u^0_{y_i }(s),
   y_{n+1}  ( u^\varepsilon_{y_{n+1}}(s) -u^0_{y_{n+1}}(s)  )
   } \right)_{L^2(\mathcal O)}ds}\\
   &\le c_4\varepsilon\int_{0}^t( \left\| u^0(s) \right\|_{H^1 \left({\mathcal Q} \right)}
    \left\| {u^\varepsilon(s) -u^0(s)  } \right\|_{H_\varepsilon ^1\left( {\mathcal O} \right) })ds\\
& \le  c_5\varepsilon \int_{0}^t\left( {\left\| {u^\varepsilon(s)  } \right\|_{H_\varepsilon ^1
   \left( {\mathcal O} \right)}^2
   + \left\| u^0(s) \right\|_{H ^1 \left( {\mathcal Q} \right)}^2 } \right)ds.
 \end{split}
\end{align}

Taking the expectation of \eqref{uc2} and using \eqref{uc3}-\eqref{uc6}, we obtain for all $t\geq 0$,
\begin{align}\label{uc7}
\begin{split}
 &\E\left( {\left\| {u^\varepsilon  \left( t \right) - u^0 \left( t \right)} \right\|_{H_g \left( \calo \right)}^2
 +\left\| {v^\varepsilon  \left( t \right) - v^0 \left( t \right)} \right\|_{H_g \left( \calo \right)}^2 }
  \right) \\
  &\le c_6\left\| {\xi ^\varepsilon   -\calm \xi ^\varepsilon } \right\|_{H_g \left( \calo \right)\times H_g \left( \calo \right)}^2 \\
 &\quad +c_7\int_0^t {\E\left( {\left\| {u^\varepsilon
  \left( s \right) - u^0 \left( s \right)} \right\|_{H_g \left( \calo \right)}^2+
  \left\| {v^\varepsilon
  \left( s \right) - v^0 \left( s \right)} \right\|_{H_g \left( \calo \right)}^2 } \right)} ds \\
  &\quad + c_8\varepsilon \int_0^t {\E\left( {1+\left\| {u^\varepsilon  \left( s \right)}
   \right\|_{H_\varepsilon ^1 \left( \calo \right)}^2  + \left\| {u^0 \left( s \right)}
    \right\|_{H^1 \left( \mathcal Q \right)}^2+\left\| {v^\varepsilon  \left( s \right)}
   \right\|_{H_\varepsilon ^1 \left( \mathcal Q \right)}^2  + \left\| {v^0 \left( s \right)}
    \right\|_{H^1 \left( \mathcal Q \right)}^2 } \right)} ds.
 \end{split}
\end{align}
By \eqref{uc7}, Lemma \ref{Tsb4} and Lemma \ref{eiv2} we find that for $t\geq 0$,
\begin{align*}
\begin{split}
 &\E\left( {\left\| {u^\varepsilon  \left( t \right) - u^0 \left( t \right)} \right\|_{H_g \left( \calo \right)}^2
 +\left\| {v^\varepsilon  \left( t \right) - v^0 \left( t \right)} \right\|_{H_g \left( \calo \right)}^2 } \right)\\
& \le c_6\left\| {\xi ^\varepsilon   -\calm \xi ^\varepsilon } \right\|_{H_g \left( \calo \right)\times H_g \left( \calo \right)}^2
+c_7\int_0^t {\E\left( {\left\| {u^\varepsilon  \left( s \right) - u^0 \left( s \right)}
  \right\|_{H_g \left( \calo \right)}^2+
  \left\| {v^\varepsilon
  \left( s \right) - v^0 \left( s \right)} \right\|_{H_g \left( \calo \right)}^2 } \right)} ds\\
 &\quad + c_9\varepsilon  +
  c_9\varepsilon t.
 \end{split}
\end{align*}
Then by Gronwall's inequlity and  Lemma \ref{aaL5.3},
we infer that for every $T>0$ and    $t \in [0, T]$,
\begin{align}\label{uc8}
\begin{split}
& \E\left( {\left\| {u^\varepsilon  \left( t \right) - u^0
  \left( t \right)} \right\|_{H_g \left( \calo \right)}^2+\left\| {v^\varepsilon  \left( t \right) - v^0
  \left( t \right)} \right\|_{H_g \left( \calo \right)}^2 } \right)\\
& \le \left( {c_6\left\| {\xi ^\varepsilon   -\calm \xi ^\varepsilon } \right\|_{H_g \left( \calo \right)\times H_g \left( \calo \right)}^2
  + c_9\varepsilon
 +c_9\varepsilon T } \right)e^{ c_7t}  \\
 & \le \left( {c_{10}\varepsilon \left\| {\xi ^\varepsilon  }
  \right\|_{H_\varepsilon ^1 \left( \calo \right)\times H_\varepsilon ^1 \left( \calo \right)}^2  +
  c_9\varepsilon+ c_9\varepsilon T  } \right)e^{ c_7t}.
 \end{split}
\end{align}
By simple computations, we get
\begin{align}\label{uc9}
\begin{split}
&\left\| {\calm u^\varepsilon
(t)   - u^0(t) } \right\|_{H_g \left( \mathcal Q \right)}^2+\left\| {\calm v^\varepsilon
(t)   - v^0(t) } \right\|_{H_g \left( \mathcal Q \right)}^2\\
 &\le \left\| {u^\varepsilon (t)  - u^0(t) } \right\|_{H_g \left( \mathcal O \right)}^2
 +\left\| {v^\varepsilon (t)  - v^0(t) } \right\|_{H_g \left( \mathcal O \right)}^2.
  \end{split}
\end{align}
Then the desired result follows from  \eqref{uc8}-\eqref{uc9}
 and Chebyshev's inequality.
\end{proof}

Next,   we discuss the limiting behavior of
invariant measures of \eqref{aeu3}
as $\eps \to 0$ by applying   Theorem \ref{Tmpc}.

Given $\eps\in(0,\varepsilon_0)$,
let $\cals^\varepsilon$  be
the collection of all limit points of \eqref{ie1}. Let
$\cals^0$  be
the collection of all invariant  of \eqref{aeu4}.
Then our main result can be stated as follows.

\begin{thm}\label{cov1}
Suppose \eqref{cs1}-\eqref{La}  and \eqref{cg}-\eqref{cs}  hold.
Then:

(i)  The set
$\bigcup\limits_{\varepsilon \in (0,\varepsilon_0) }
  \cals^{\varepsilon } $ is  tight in the sense that
  for every $\delta>0$, there exists $M=M(\delta)>0$
  such that
$$
\mu^\eps
(K_\varepsilon(M) ) \ge 1-\delta,
\quad \forall  \ \eps\in(0, \eps_0), \
\forall \  \mu^\eps
\in  \cals^{\varepsilon },
$$
where $K_\varepsilon(M)$
is   defined by \eqref{comkem}.

(ii)   If
$\varepsilon_n \to 0$ and
   $\mu^{\varepsilon_n}  \in \cals^{\varepsilon_n} $,
   then there exists a
subsequence $\varepsilon_{n_m}$ and an invariant   measure
$\mu^{ 0} \in \cals^{0}$
such that
$ \mu^{\varepsilon_{n_m}} \rightarrow \mu^{0}$ weakly when $n_m\rightarrow \infty$.
\end{thm}

\begin{proof}
$(i)$.
By the arguments of Theorem \ref{Tie1}, one can check that the set
$\bigcup\limits_{\varepsilon \in (0,\varepsilon_0) }
  \cals^{\varepsilon } $ is  tight.

$(ii)$.  Since $\eps_n \to 0$, there exists
a subsequence which is still denoted by
$\{\eps_n\}_{n=1}^\infty$
such that
$\{\eps_n\}_{n=1}^\infty$ is decreasing and
$\eps_n \to 0$.
Then by  Theorem \ref{cov1} $(i)$, we obtain
from Theorem \ref{Tmpc} $(i)$ that
the sequence  $\{\mu^{\varepsilon_n}
\circ \mathcal{M} ^{-1} \}_{n=1}^\infty$
is tight on $L^2(\mathcal{Q})\times L^2(\mathcal{Q})$,
and hence there exists
a subsequence $\{\mu^{\varepsilon_{n_m}} \}_{m=1}^\infty$
and
 a probability measure $\mu$
 on  $L^2(\mathcal{Q})\times L^2(\mathcal{Q})$
 such that
  such that
  $\mu^{\varepsilon_{n_m}}\circ \calm^{-1} \to \mu$ weakly
  as $m\to \infty$.
  Then by Theorem \ref{Tmpc} $(ii)$ and Theorem \ref{Tee}
we find
  that
  $\mu$ must  belong to $\cals^{0 }$, which completes the proof.
 \end{proof}

As an immediate consequence of
Theorem  \ref{cov1}, we have the following convergence result.

\begin{thm}\label{cov2}
Suppose \eqref{cs1}-\eqref{La}, \eqref{uc0}  and \eqref{cg}-\eqref{cs} hold.
Let    $ {\varepsilon_n}
\in (0,\varepsilon_0)$ for all $n\in \N$  such that
$\varepsilon_n \to 0$.
If   $\mu^{\varepsilon_n} $ and $\mu^{ 0}$
are  the unique  invariant measures
of problem \eqref{aeu3} with $\varepsilon$
replaced by $\varepsilon_n$ and problem \eqref{aeu4},
respectively,  then
$ \mu^{\varepsilon_{n }} \rightarrow \mu^{0}$ weakly.
\end{thm}

\begin{proof}
Note that in the
present case,  by Theorem \ref{Tuim} and  Theorem \ref{Tuima},   for every
$\varepsilon\in [0,\varepsilon_0)$,
problem \eqref{aeu3} and  \eqref{aeu4}) has a unique invariant measure,
which along with Theorem \ref{cov1} implies the desired result.
\end{proof}


\begin{thebibliography}{10}

\bibitem{arrieta2006dynamics}
{\sc Jos{\'e} M. Arrieta, Alexandre N. Carvalho,  and German Lozada-Cruz},
{\em Dynamics in dumbbell domains I. Continuity of the set of equilibria},
Journal of Diferential Equations, 231(2): 2006, pp.~551--597.


\bibitem{A1}
{\sc Jos{\'e} M. Arrieta, Alexandre N. Carvalho,  and German Lozada-Cruz},
{\em Dynamics in dumbbell domains II. The limiting problem},
Journal of Diferential Equations, 247(1): 2009, pp.~174--202.

\bibitem{A2}
{\sc Jos{\'e} M. Arrieta, Alexandre N. Carvalho,  and German Lozada-Cruz},
{\em Dynamics in dumbbell domains III. Continuity of attractors},
Journal of Diferential Equations, 247(1): 2009, pp.~225--259.

\bibitem{brzezniak2017invariant}
{\sc Zdzislaw Brzezniak,  Elzbieta Motyl,  and Martin Ondrejat},
{\em Invariant measure for the stochastic Navier--Stokes equations in unbounded 2D domains},
 Annals of Probability, 45(5): 2017, pp.~3145--3201.

\bibitem{brzezniak2016invariant}
{\sc Zdzislaw Brzezniak,  Martin  Ondrejat, and Jan Seidler},
{\em Invariant measures for stochastic nonlinear beam and wave equations},
Journal of Differential Equations, 260(5): 2016, pp.~4157--4179.

\bibitem{caraballo2007synchronization}
{\sc Tomas Caraballo, Igor D.  Chueshov,  and Peter E. Kloeden},
{\em Synchronization of a stochastic reaction-diffusion system on a thin two-layer domain},
SIAM Journal on Mathematical Analysis, 38(5): 2007, pp.~1489--1507.

\bibitem{chen2020limiting}
{\sc Lifeng Chen, Zhao  Dong, Jifa Jiang,  and  Jianliang Zhai},
{\em On limiting behavior of stationary measures for stochastic evolution systems with small noise intensity},
Science China Mathematics, 63(8): 2020, pp.~1463--1504.

\bibitem{chen2021invariant}
{\sc Zhang Chen, Xiliang Li, and Bixiang Wang},
{\em Invariant measures of stochastic delay lattice systems},
Discrete \& Continuous Dynamical Systems-B, 26(6): 2020, pp.~3235--3269.

\bibitem{chueshov2008random}
{\sc Igor Chueshov, and Sergei Kuksin},
{\em Random kick-forced 3D Navier-Stokes equations in a thin domain},
Archive for Rational Mechanics and Analysis, 188(1): 2008, pp.~117--153.

\bibitem{chueshov2008stochastic}
{\sc Igor Chueshov, and Sergei Kuksin},
{\em Stochastic 3D Navier-Stokes equations in a thin domain and its $\alpha$-approximation},
Physica D: Nonlinear Phenomena, 237(10-12): 2008, pp.~1352--1367.

\bibitem{ciuperca1996reaction}
{\sc Ionel S. Ciuperca},
{\em Reaction--diffusion equations on thin domains with varying order of thinness}, Journal of Diferential Equations, 126(2): 1996, pp.~244--291.

\bibitem{CDF97}
{\sc Hans Crauel, Arnaud Debussche,  and  Franco Flandoli},
{\em Random attractors}, Journal of Dynamics and Differential Equations, 9(2): 1997, pp.~307--341.

\bibitem{CF94}
{\sc Hans Crauel, and Franco Flandoli},
{\em Attractors for random dynamical systems}, Probability Theory and Related Fields, 100: 1994, pp.~365--393.

\bibitem{eckmann2001invariant}
{\sc Jean-Pierre Eckmann,  and Martin Hairer},
{\em Invariant measures for stochastic partial differential equations in unbounded domains}, Nonlinearity, 14(1): 2001, pp.~133--151.

\bibitem{Fit61}
{\sc Richard FitzHugh},
{\em Impulses and physiological states in theoretical models of nerve membrane}, Biophysical Journal, 1(6): 1961, pp.~445--466.

\bibitem{GW18}
{\sc Anhui Gu, and Bixiang Wang},
{\em Asymptotic behavior of random FitzHugh-Nagumo systems driven by colored noise}, Discrete Continuous Dynamical Systems-Series B, 23(4): 2018, pp.~1689--1720.

\bibitem{hale1992damped}
{\sc Jack K. Hale, and Genevieve Raugel},
{\em A damped hyperbolic equation on thin domains}, Transactions of the American Mathematical Society, 329(1): 1992, pp.~185--219.

\bibitem{hale1992reaction}
{\sc Jack K. Hale, and Genevieve Raugel},
{\em Reaction-diffusion equation on thin domains}, Journal de Math{\'e}matiques Pures et Appliqu{\'e}es, 71(1): 1992, pp.~33--95.

\bibitem{hale1995reaction}
{\sc Jack K. Hale, and Genevieve Raugel},
{\em A reaction-diffusion equation on a thin L-shaped domain}, Proceedings of the Royal Society of Edinburgh Section A: Mathematics, 125(2): 1992, pp.~33--95.

\bibitem{HJLY16}
{\sc Wen Huang,  Min Ji, Zhenxin Liu, and Yingfei Yi},
{\em Stochastic stability of measures in gradient systems}, Physica D: Nonlinear Phenomena, 314: 2016, pp.~9--17.

\bibitem{kim2006invariant}
{\sc Jong U. Kim},
{\em Invariant measures for a stochastic nonlinear Schr{\"o}dinger equation}, Indiana University mathematics journal, 55(2): 2006, pp.~687--717.

\bibitem{li2018limiting}
{\sc Dingshi Li, Kening Lu,  Bixiang Wang, and Xiaohu Wang},
{\em Limiting behavior of dynamics for stochastic reaction-diffusion equations with additive noise on thin domains}, Discrete \& Continuous Dynamical Systems, 38(1): 2018, pp.~187--208.

\bibitem{li2019limiting}
{\sc Dingshi Li, Kening Lu, Bixiang Wang, and  Xiaohu Wang},
{\em Limiting dynamics for non-autonomous stochastic retarded reaction-diffusion equations on thin domains}, Discrete \& Continuous Dynamical Systems, 39(7): 2019, pp.~3717--3747.

\bibitem{li2017limiting}
{\sc Dingshi Li, Bixiang Wang, and Xiaohu Wang},
{\em Limiting behavior of non-autonomous stochastic reaction-diffusion equations on thin domains}, Journal of Differential Equations, 262(3): 2017, pp.~1575--1602.

\bibitem{li2021limiting}
{\sc Dingshi Li, Bixiang Wang, and  Xiaohu Wang},
{\em Limiting Behavior of Invariant Measures of Stochastic Delay Lattice Systems}, Journal of Dynamics and Differential Equations, 2021, pp.~1--35.

\bibitem{li2021periodic}
{\sc Dingshi Li, Bixiang  Wang, and Xiaohu Wang},
{\em Periodic measures of stochastic delay lattice systems}, Journal of Differential Equations, 272: 2021, pp.~74--104.

\bibitem{li2018regular}
{\sc Fuzhi Li, Yangrong Li, and Renhai Wang},
{\em Regular measurable dynamics for reaction-diffusion equations on narrow domains with rough noise}, Discrete \& Continuous Dynamical Systems, 38(7): 2018, pp.~3663--3685.

\bibitem{LY16}
{\sc Yangrong Li, and Jinyan Yin},
{\em A modified proof of pullback attractors in a Sobolev space for stochastic Fitzhugh-Nagumo equations}, Discrete and Continuous Dynamical Systems-B, 21(4): 2016, pp.1203--1223.

\bibitem{liu2010poisson}
{\sc Weishi Liu,  and Bixiang Wang},
{\em Poisson--Nernst--Planck systems for narrow tubular-like membrane channels}, Journal of Dynamics and Differential Equations, 22(3): 2010, pp.~413--437.

\bibitem{liu22}
{\sc Xianming Liu},
{\em The $\alpha$-dependence of the invariant measure of stochastic real
  Ginzburg-Landau equation driven by $\alpha$-stable L{\'e}vy processes}, Journal of Differential Equations, 314: 2022, pp.~418--445.

\bibitem{liu2022}
{\sc Xianming Liu},
{\em Limits of invariant measures of stochastic Burgers equations driven by two kinds of $\alpha$-stable processes}, Stochastic Processes and their Applications, 146: 2022, pp.~1--21.

\bibitem{misiats2016existence}
{\sc Oleksandr Misiats, Oleksandr  Stanzhytskyi,  and Nung K. Yip},
{\em Existence and uniqueness of invariant measures for stochastic reaction-diffusion equations in unbounded domains}, Journal of Theoretical Probability, 29: 2016, pp.~996--1026.

\bibitem{NAY62}
{\sc Jinichi Nagumo,Suguru Arimoto,and Shuji Yoshizawa},
{\em An active pulse transmission line simulating nerve axon}, Proceedings of the IRE, 50(10): 1962, pp.~2061--2070.

\bibitem{prizzi2001effect}
{\sc Martino Prizzi,  and Krzysztof P. Rybakowski},
{\em The effect of domain squeezing upon the dynamics of reaction-diffusion equations}, Journal of Differential Equations, 173(2): 2001, pp.~271--320.

\bibitem{raugel1993navier}
{\sc Genevi{\`e}ve Raugel,  and George R. Sell},
{\em Navier-Stokes equations on thin 3D domains. I. Global attractors and global regularity of solutions}, Journal of the American Mathematical Society, 6(3): 1993, pp.~503--568.

\bibitem{shi2019asymptotic}
{\sc Lin Shi,  Renhai Wang,  Kening Lu,  and Bixiang Wang},
{\em Asymptotic behavior of stochastic FitzHugh-Nagumo systems on unbounded thin domains}, Journal of Differential Equations, 267(7): 2019, pp.~4373--4409.

\bibitem{Wang09}
{\sc Bixiang Wang},
{\em Pullback attractors for the non-autonomous FitzHugh--Nagumo system on unbounded domains}, Nonlinear Analysis: Theory, Methods \& Applications, 70(11): 2009, pp.~3799--3815.

\bibitem{wang2019dynamicsf}
{\sc Bixiang Wang},
{\em Dynamics of fractional stochastic reaction-diffusion equations on
unbounded domains driven by nonlinear noise}, Journal of Differential Equations, 268(1): 2019, pp.~1--59.

\bibitem{wang2019dynamics}
{\sc Bixiang Wang},
{\em Dynamics of stochastic reaction-diffusion lattice systems driven by nonlinear noise},
 Journal of Mathematical Analysis and Applications, 477(1): 2019, pp.104--132.

\bibitem{WGW21}
{\sc Renhai Wang,  Boling Guo, and Bixiang Wang},
{\em Well-posedness and dynamics of fractional
  FitzHugh-Nagumo systems on $\R^n$ driven by nonlinear noise}, Science China Mathematics, 64: 2021, pp.~2395--2436.

\bibitem{Wang2008}
{\sc Weishi Liu, and Bixiang Wang},
{\em Asymptotic behavior of the FitzHugh-Nagumo system}, Leading-edge Research on Evolution Equations,  2008, pp.~131.

\bibitem{Huang17}
{\sc Zhen Zhang, and Jianhua Huang},
{\em Dynamics of stochastic partly dissipative systems on time-varying domain}, Stochastic Analysis and Applications, 35(1): 2017, pp.~89--109.

\bibitem{ZS21}
{\sc Junyilang Zhao,  and Jun Shen},
{\em Smooth invariant manifolds for a randomly perturbed non-autonomous coupled system and their approximations}, Journal of Differential Equations, 303: 2021, pp.~86--122.

\bibitem{Zhao21}
{\sc Wenqiang Zhao},
{\em Wong--Zakai approximations of the non-autonomous stochastic FitzHugh--Nagumo system on $\R^n$ in higher regular spaces}, Journal of Mathematical Physics, 62(8): 2021.












\end{thebibliography}
\end{document}